\documentclass[11pt]{article}
\usepackage{pxfonts}
\usepackage{yfonts}
\usepackage{dsfont}
\usepackage{graphicx}
\usepackage{relsize}
\usepackage{color}
\usepackage[hidelinks]{hyperref}

\def\bel{\begin{equation}\label}
\def\eeq{\end{equation}}
\def\ds{\displaystyle}

\def\mt{\longrightarrow}
\def\v{\vskip 1em}

\def\ve{\varepsilon}
\def\R{\mathbb R}
\def\Z{\mathbb Z}
\def\C{\mathfrak{B}}

\def\N{{\bf N}}
\def\exp{{\bf exp}}
\def\Re{{\bf Re}}
\def\Im {{\bf Im}}
\def\S{{\bf S}}

\def\F{{\bf F}}

\def\O{{\bf O}}
\def\Q{{\bf Q}}
\def\D{{\bf D}}

\def\B{{\bf B}}
\def\H{{\bf H}}
\def\L{{\bf L}}
\def\T{{\bf T}}
\def\K{{\bf K}}

\def\V{{\bf V}}

\def\BMO{{\bf BMO}}

\def\p{{\partial}}

\def\b{{\bf b}}
\def\i{{\bf i}}

\def\Hat{\widehat}

\def\bar{\overline}
\def\supp{{\bf supp}}

\def\dist{{\bf dist}}
\def\diam{\hbox{diam}}

\def\M{{\bf M}}

\def\vol{{\bf vol}}

\def\alpha{\alphaup}
\def\beta{\betaup}
\def\gamma{\gammaup}
\def\delta{\deltaup}
\def\theta{\thetaup}
\def\xi{{\xiup}}
\def\eta{{\etaup}}
\def\tau{{\tauup}}
\def\rho{{\rhoup}}
\def\phi{{\phiup}}
\def\psi{{\psiup}}
\def\lambda{{\lambdaup}}
\def\omega{\omegaup}
\def\varphi{{\varphiup}}
\def\gamma{{\gammaup}}
\def\c{{\bf c}}

\def\t{{\bf t}}

\def\m{{\bf m}}

\newtheorem{remark}{Remark}[section]

\begin{document}
 \[\begin{array}{cc}\hbox{\LARGE{\bf Regularity of multi-parameter Fourier integral operators}}
 \end{array}\]
 
 \[\hbox{Mengmeng Dou~~~~~~~~Zipeng Wang~~~~~~~~Jiashu Zhang}\]
\begin{abstract}
We study a new class of Fourier integral operators defined in $\R^\N$. Their  symbols  are allowed to satisfy a differential inequality with certain multi-parameter characteristic. We prove these operators of order $-{\N-1\over 2}$   bounded from the classical, atom decomposable $\H^1$-Hardy space to $\L^1(\R^\N)$. As a result, we obtain a sharp $\L^p$-estimate. 
\end{abstract}

\section{Introduction}
\setcounter{equation}{0}
A classical Fourier integral operator $\F$ is defined by
\bel{Ff}
\F f(x)~=~\int_{\R^\N}e^{2\pi\i \Phi(x,\xi)} \sigma(x,\xi) \Hat{f}(\xi)d\xi
\eeq
where
$\sigma(x,\xi)\in\mathcal{C}^\infty(\R^\N\times\R^\N)$ has a compact support in $x$. 
The phase $\Phi$ is  real-valued, homogeneous of degree $1$ in $\xi$ and smooth in $(x,\xi)$ for $\xi\neq0$. Moreover, it satisfies   
 the non-degeneracy condition
\bel{nondegeneracy}
 \det\left[{\p^2\Phi\over \p x\p \xi}\right]\left(x,\xi\right)~\neq~0,\qquad \xi\neq0
 \eeq
 on the support of $\sigma(x,\xi)$.
 
$\diamond$  {\small Throughout,  $\C>0$ is a generic constant depending on the subindices.}

We say $\sigma\in \S^{-\m}$ if 
\bel{class}
\left|\p_\xi^\alpha\p_x^\beta \sigma(x,\xi)\right|~\leq~\C_{\alpha~\beta}  \left({1\over 1+|\xi|}\right)^{|\alpha|+\m}
\eeq
for every multi-indices $\alpha,\beta$.

For $\sigma\in \S^0$, 
$\F$ defined in (\ref{Ff})-(\ref{nondegeneracy}) is  bounded on $\L^2(\R^\N)$ as shown by  Eskin \cite{Eskin} and H\"{o}rmander \cite{Hormander}. On the other hand,   $\F$ of order zero is not bounded on $\L^p(\R^\N)$ if $p\neq2$. 
Consider
\[\sigma(x,\xi)~=~a(x)\left(1+|\xi|\right)^{-\m},\qquad \Phi(x,\xi)~=~x\cdot\xi\pm|\xi|\]
for which $a\in\mathcal{C}^\infty_o(\R^\N)$ and $a(x)\neq0$ at $|x|=1$. 
 Then, $\F$  is not bounded on $\L^p(\R^\N)$ for  $\left|{1\over p}-{1\over 2}\right|>{\m\over \N-1}$.
See {\bf 6.13}, chapter IX in the book of Stein \cite{Stein}.
The next result has been conjectured naturally. 

Suppose $\sigma\in \S^{-\m}$ for $0\leq\m<(\N-1)/2$. We have
  \bel{Result A}
  \begin{array}{cc}\ds
  \left\| \F f\right\|_{\L^p(\R^\N)}~\leq~\C_p~\left\| f\right\|_{\L^p(\R^\N)},\qquad 
\left|  {1\over p}- {1\over 2}\right|~\leq~{\m\over \N-1}.
  \end{array}
 \eeq
This optimal $\L^p$-estimate was first investigated by   Duistermaat and H\"{o}rmander  \cite{Duistermaat-Hormander}, then by  Colin de Verdi\'{e}re and Frisch \cite{Colin-Frisch},  Brenner \cite{Brenner}, Peral \cite{Peral}, Miyachi \cite{Miyachi}, Beals \cite{Beals} and eventually proved by Seeger, Sogge and Stein \cite{Seeger-Sogge-Stein}.

In order to obtain (\ref{Result A}), the key estimate  is to  show that $\F$ of order $-{\N-1\over 2}$ is bounded from $\H^1$-Hardy space to $\L^1(\R^\N)$.
\v
{\bf Seeger-Sogge-Stein theorem, 1991}~~{\it Let $\F$ defined as (\ref{Ff})-(\ref{nondegeneracy}). Suppose $\sigma\in\S^{-{\N-1\over 2}}$. We have
\bel{Result A H}
\left\| \F f\right\|_{\L^1(\R^\N)}~\leq~\C~\left\| f\right\|_{\H^1(\R^\N)}.
\eeq}
\begin{remark}  $\H^1(\R^\N)$  is the $\H^1$-Hardy space  investigated by Fefferman and Stein \cite{Fefferman-Stein}. Furthermore, it has a characterization of atom decomposition established by Coifman \cite{Coifman}.
\end{remark}
Over the several past decades, the theory of Fourier integral operators has been extensively developed. 
For instance, a degenerate Fourier integral operator  is introduced by Seeger \cite{Seeger}. Certain bilinear Fourier integrals have invented by Rodriguez-L\'{o}pez, Rule and Staubach \cite{Lopez-Rule-Staubach} and 
Kato, Miyachi and Tomita \cite{Kato-Miyachi-Tomita}. A class of bi-parameter Fourier integral operators has investigated by Hong, Lu and Zhang \cite{Hong-Lu-Zhang}. Furthermore, see Ruzhansky and Sugimoto \cite{Ruzhansky-Sugimoto} and Sindayigaya \cite{Sindayigaya} for  the regarding global estimates. More recently, Wu and Yang \cite{Wu-Yang} proves the $\L^p$-boundedness for rough Fourier integral operators.

In this paper, we give a multi-parameter extension  to {\bf Seeger-Sogge-Stein theorem}.

\subsection{Multi-parameter extensions}
The study of certain operators  that  commute with a  family of multi-parameter dilations,  dates back to the time of  Jessen, Marcinkiewicz and Zygmund.  
The $\L^p$-theory for the strong maximal function and singular integrals defined on product spaces have been established. For instance,  see the references by Cordoba and Fefferman \cite{Cordoba-Fefferman}, Fefferman and Stein \cite{R.Fefferman-Stein}, Journ\'{e} \cite{Journe'},  Fefferman \cite{R.Fefferman}   and 
M\"{u}ller, Ricci and Stein \cite{Muller-Ricci-Stein}. 

In particular, for $0<p\leq1$, a bi-parameter  Hardy space, denoted by $\H^p\times \H^p(\R^{\N_1}\times\R^{\N_2})$ was introduced by  M.~Malliavin and P.~Malliavin \cite{Malliavin} and Gundy and Stein \cite{Gundy-Stein}. Such a Hardy space defined by the corresponding bi-parameter Littlewood-Paley inequality  cannot be characterized in terms of  "rectangle atoms". See the counter-example of Carleson \cite{Carleson}. Surprisingly, by testing on any single rectangle atom and using a geometric covering lemma due to Journ\'{e} \cite{Journe'}, Fefferman \cite{R.Fefferman} is able to conclude that a bi-parameter Calder\'{o}n-Zygmund operator defined on $\R^{\N_1}\times\R^{\N_2}$ is bounded from $\H^p\times \H^p(\R^{\N_1}\times\R^{\N_2})$ to $\L^p(\R^{\N_1}\times\R^{\N_2})$. 

Consider $\N=\N_1+\N_2+\cdots+\N_n$ where $n\ge2$ is the number of parameters. We write $\xi=(\xi_1,\xi_2,\ldots,\xi_n)^T\in\R^{\N_1}\times\R^{\N_2}\times\cdots\times\R^{\N_n}=\R^\N$. Denote $\rho=(\rho_1,\rho_2,\ldots,\rho_n)$ for which $\rho_i\ge0, i=1,2\ldots,n$. 

We say $\sigma\in\S^{-\m}_\rho$ if
\bel{Class}
\begin{array}{cc}\ds
\left|\p_\xi^\alpha \p_x^\beta \sigma(x,\xi)\right|~\leq~\C_{\alpha~\beta}~ \prod_{i=1}^n \left({1\over 1+|\xi_i|}\right)^{|\alpha_i|+\rho_i} 
\\\\ \ds
\m=\rho_1+\rho_2+\cdots+\rho_n,\qquad \rho_i=\m\theta_i,\qquad\hbox{${\N_i-1\over \N-1}<\theta_i<{\N_i\over \N-1}$},\qquad  i=1,2,\ldots,n.
\end{array}
\eeq
for every multi-index $\alpha$.
\v
{\bf Theorem One}~~
{\it Let $\F$ defined in (\ref{Ff})-(\ref{nondegeneracy}). Suppose $\sigma\in \S^{-{\N-1\over 2}}_\rho$. We have
	\bel{Result One H}
	\left\| \F f\right\|_{\L^1(\R^\N)} ~\leq~\C_\rho~\left\| f\right\|_{\H^1(\R^\N)}.
	\eeq 
	Suppose $\sigma\in \S^{-\m}_\rho$ for $0\leq\m<(\N-1)/2$. We have
\bel{Result One}
\begin{array}{cc}\ds
	\left\| \F f\right\|_{\L^p(\R^\N)}~\leq~\C_{\rho~p}~\left\| f\right\|_{\L^p(\R^\N)},\qquad 
	\left|{1\over p}- {1\over 2}\right|~\leq~{\m\over \N-1}.
\end{array}
\eeq}
\begin{remark}  $\H^1(\R^\N)$ in (\ref{Result One H}) is the same $\H^1$-Hardy space  which has an atom decomposition.	
\end{remark}
In contrast to the $\H^p\times \H^p\mt\L^p$-estimate for the bi-parameter Calder\'{o}n-Zygmund operator, 
$\F$ defined in (\ref{Ff}) with $\sigma\in\S^{-{\N-1\over 2}}_\rho$ is an example of multi-parameter operators  bounded from the classical, atom decomposable $\H^1(\R^\N)$ to $\L^1(\R^\N)$.

\subsection{Sketch on the proof of Theorem One}

In next section, we introduce a new framework where the frequency space is decomposed into  infinitely many
dyadic cones.  Each consisting partial operator has a Fourier transform supported on  these dyadic cones.   For  the sake of clarity,  we first introduce a 2-parameter heuristic estimate  $(\R^{\N_1}\times\R^{\N_2})$ in Section \ref{sub:2-para}. More generally,  in Section \ref{sub:general multi}, we give a General multi-parameter dyadic decomposition case. 

 In Section \ref{sec:geometric}, we decompose $\R^\N$ into finite
geometric cones. The ingenious construction was  initially given by Fefferman  \cite{Fefferman'} and later refined by Seeger, Sogge and Stein \cite{Seeger-Sogge-Stein}  in their study of Fourier integral operators.

In Section \ref{sec:L^2 of F }, we provide the proof of $\L^2$-boundedness of  $\F$.
The kenel of the partial operator we defined in  Section \ref{sec:dyadic cone}  enjoys certain majorization properties, accumulated as {\bf Lemma One}.  We show that $\H^1\mt\L^1$-boundedness of $\F$ by applying {\bf Lemma One}  in Section \ref{sec:H^1-L^1 of F}.

In order to prove {\bf Lemma One}, we need to combine the two different frameworks in  Section \ref{sec:dyadic cone} and Section \ref{sec:geometric} . The proof of {\bf Lemma One} is completed in Section \ref{sec:Lemma One}.

In  Section \ref{sec:H^1-L^1 of F^*},  we prove $\H^1\mt\L^1$-boundedness of adjoint operator $\F^*$.

Finally,  we show that  $\L^p$-estimate of $\F$ by complex interpolation in Section \ref{sec:L^p of F}.

\section{Decompose $\R^\N$ into dyadic cones}\label{sec:dyadic cone}
\setcounter{equation}{0}

\subsection{A 2-parameter heuristic estimate $(\R^{\N_1}\times\R^{\N_2})$ }\label{sub:2-para}
Let $\varphi\in\mathcal{C}^\infty_o(\R)$ be a smooth bump function  such that $\varphi(t)=1$ if $|t|\leq1$ and $\varphi(t)=0$ for $|t|>2$.
Define
\bel{phi_j}
\phi(\xi)~=~\varphi(|\xi|),\qquad
\phi_j(\xi)~=~\varphi\left[ 2^{-j} |\xi|\right]-\varphi\left[2^{-j+1}|\xi|\right],\qquad j\in\Z.
\eeq
Let $t$ be non-negative integer.  Define 
\begin{equation}\label{delta_t}
	\delta_t(\xi)~=~\varphi\left[ 2^{-t}\frac{|\xi_1|}{|\xi_2|} \right]-\varphi\left[2^{-t+1}\frac{|\xi_1|}{|\xi_2|} \right]
\end{equation}
whose support is contained in the dyadic cone 
\begin{equation}\label{cone of delta}
	\hbox{V}_t~=~ \Bigg\{  \xi\in\R^\N~\colon~      2^{t-1}~<~ {|\xi_1|\over|\xi_2|}~<~2^{t+1} \Bigg\}.
\end{equation}

\begin{figure}[h]
	\centering
	\includegraphics[scale=0.40]{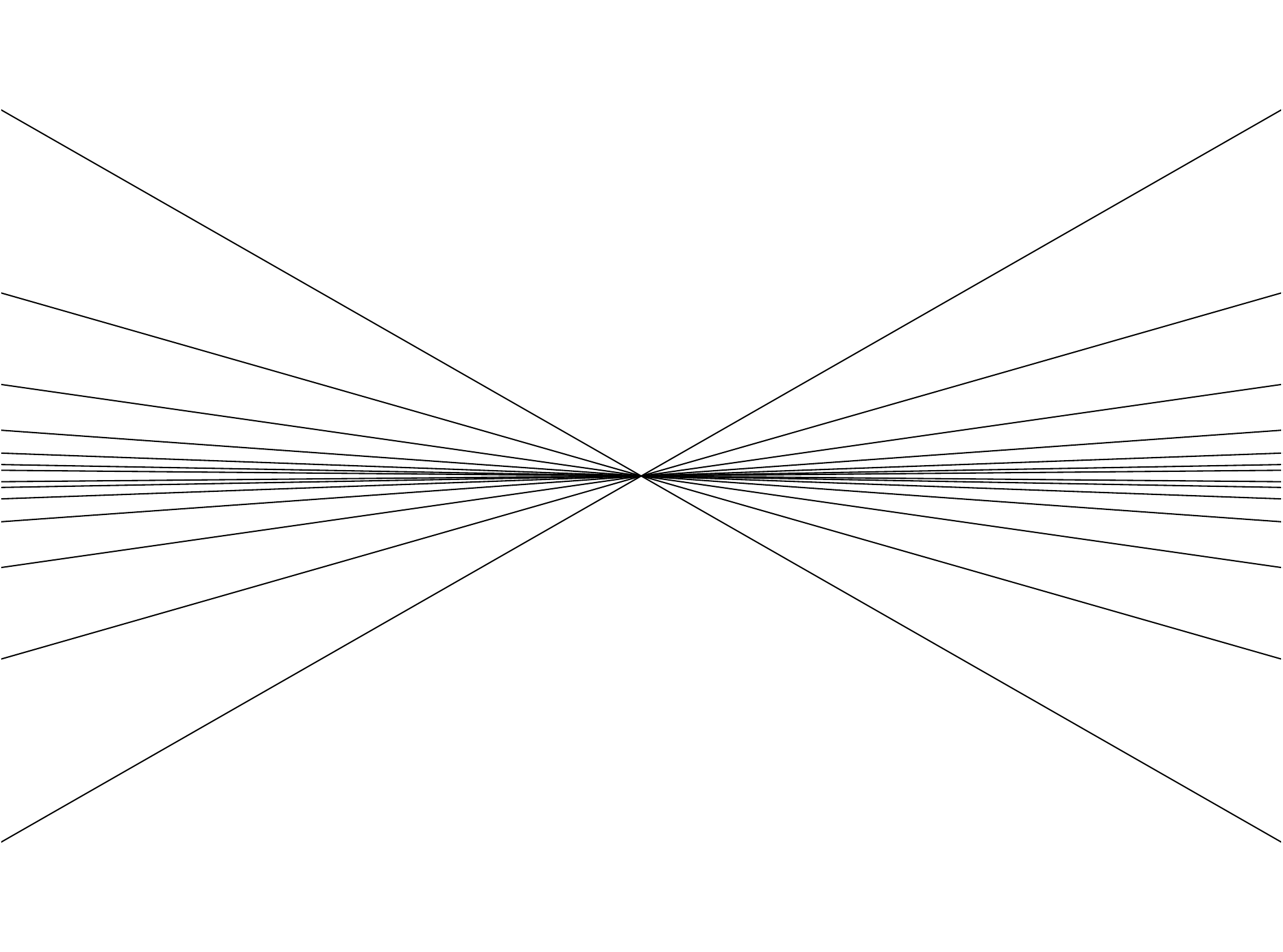}
\end{figure}
A direct computation shows  
\begin{equation}\label{delta}
	\left|\partial _\xi^\alpha \delta_t(\xi)  \right|~\leq~ \C~|\xi_1|^{-|\alpha_1|}|\xi_2|^{-|\alpha_2|}
\end{equation}
for  every $t$ and multi-index $\alpha.$

Consider 
\begin{equation}
	\Delta(\xi)=\sum_{t\geq 0}\delta_t(\xi)
\end{equation}
which has  a support inside the  conical  region:$|\xi_1|\geq|\xi_2|.$  

Define
\begin{equation}\label{Fdelta}
	\F^\triangle f(x)~=~\int_{\R^\N} e^{2\pi\i \Phi(x,\xi)} \Delta(\xi) \sigma(x,\xi)\Hat{f}(\xi) d\xi.
\end{equation}
For symmetry reason, it is suffice to prove (\ref{Result One H})-(\ref{Result One}) for $\F^\triangle$ instead.

Given $j>0$, we can divide the interval of $t$  into three ranges for discussion.
\bel{I,II1}
0\leq t<j/2,\qquad\qquad  j/2\leq t<j,\qquad\qquad t\ge j.
\eeq

Recall that $\phi_j$ and $\delta_t$ are defined in (\ref{phi_j}) and (\ref{delta_t}), respectively. Consider 
\begin{equation}\label{lambda}
	\begin{array}{cc}\ds
		{\F}^\Delta_{tj}f(x)=\int_{\R^\N}f(y)\Lambda_{tj}(x,y)dy,
		\\\\ \ds
		\Lambda_{tj}(x,y)=\int_{\R^\N}  e^{2\pi\i \big[\Phi(x,\xi)-y\cdot\xi \big]}\delta_t(\xi)\sigma(x,\xi)\phi_j(\xi)d\xi.
	\end{array}
\end{equation}

\v
\subsection{General multi-parameter case}\label{sub:general multi}
Let $\varphi\in\mathcal{C}^\infty_o(\R)$ be the smooth bump function as before.
Denote $\t=(t_2,\ldots,t_n)$ for which $t_i, i=2,\ldots,n$ are non-negative integers. 
We define
\bel{delta_t}
\begin{array}{cc}\ds
	\delta_\t(\xi)~=~\prod_{i=2}^n \delta_{t_i}(\xi),
	\qquad
	\delta_{t_i}(\xi)~=~ \varphi\left[2^{-t_i}{|\xi_1|\over|\xi_i|}\right]-\varphi\left[2^{-t_i+1}{|\xi_1|\over|\xi_i|}\right]
\end{array}
\eeq
whose support is contained in the dyadic cone
\bel{Cone}
\hbox{V}_\t~=~ \Bigg\{  \xi\in\R^\N~\colon~      2^{t_i-1}~<~ {|\xi_1|\over|\xi_i|}~<~2^{t_i+1},~i=2,\ldots,n \Bigg\}.
\eeq

A  direct computation shows
\bel{delta_l Diff Ineq}
\left| \p_\xi^\alpha   \delta_\t(\xi)\right|~\leq~\C_\alpha~  |\xi_1|^{-|\alpha_1|}\prod_{i=2}^n |\xi_i|^{-|\alpha_i|}
\eeq
for every $(n-1)$-tuple $\t$ and every multi-index $\alpha$.

\v
Consider
\bel{Delta1}
\Delta(\xi)~=~\sum_{t_i\ge0,~ i=2,\ldots,n} \delta_\t(\xi)
\eeq
which has a support inside the conical region: $|\xi_1|\ge|\xi_i|, i=2,\ldots,n$.

Redefine
\bel{F tri}
\begin{array}{lr}\ds
	\F^\triangle f(x)~=~\int_{\R^\N} e^{2\pi\i \Phi(x,\xi)} \Delta(\xi) \sigma(x,\xi)\Hat{f}(\xi) d\xi,
\end{array}
\eeq
where the $\Delta(\xi)$ is defined by (\ref{Delta1}).

For symmetry reason, it is suffice to prove (\ref{Result One H})-(\ref{Result One}) for $\F^\triangle$ instead. 

Given $j>0$, we assert $I\cup II\cup III=\{2,\ldots,n\}$ such that
\bel{I,II}
0\leq t_i<j/2,~~~~ i\in I,\qquad  j/2\leq t_i<j,~~~~ i\in II,\qquad t_i\ge j,~~~~ i\in III.
\eeq
\begin{remark}\label{rmk:I,II,III}
	There are  $3^{n-1}$ such partitions: $I\cup II \cup III=\{2,\ldots,n\}$. 
\end{remark}
Let  $I\cup II\cup III$ to be fixed. Define
\bel{Delta_t j}
\Delta_{\t j~\left[I, \flat, \sharp\right]}(\xi)~=~ \mathfrak{S}^\flat_j(\xi)\mathfrak{S}^\sharp_j(\xi)\prod_{i\in I} \delta_{t_i}(\xi)
\eeq
where
\bel{S sharp flat}
\begin{array}{cc}\ds
	\mathfrak{S}^\flat_j(\xi)~=~\prod_{i\in II}~\sum_{j/2\leq t_i< j} \delta_{t_i}(\xi),
	\\\\ \ds 
	\mathfrak{S}^\sharp_j(\xi) ~=~\prod_{i\in III}~\sum_{t_i\ge j} \delta_{t_i}(\xi)
	~=~\prod_{i\in III} \left\{1-\varphi\left[2^{-j+1}{|\xi_1|\over|\xi_i|}\right]\right\}.
\end{array}
\eeq
\begin{remark}\label{rmk:partial=0}
	Observe that
	$\p_{\xi_1}^{\alpha_1}\p_{\xi_i}^{\alpha_i} \left[1-\varphi\left[2^{-j+1}{|\xi_1|\over|\xi_i|}\right]\right]=0$ whenever ${|\xi_1|\over |\xi_i|}<2^{j-1}$ or ${|\xi_1|\over |\xi_i|}>2^j$ and $|\alpha_1|+|\alpha_i|>0$.
\end{remark}
From  direct computation, we find
\bel{delta_j Diff Ineq}
\begin{array}{cc}\ds
	\left| \p_{\xi_1}^{\alpha_1}\prod_{i\in III} \p_{\xi_i}^{\alpha_i}   \mathfrak{S}^\sharp_j(\xi)\right|~\leq~\C_\alpha~ |\xi_1|^{-|\alpha_1|}\left[ 2^{-j}|\xi_1|\right]^{-\sum_{i\in III}|\alpha_i|}
\end{array}
\eeq
for every multi-indices $\alpha_1$ and $\alpha_i, i\in III$.

Recall $\phi_j, j\in\Z$ defined in (\ref{phi_j}).  
Consider
\bel{Delta_tj F}
\begin{array}{cc}\ds
	\F^\triangle_{\t j~\left[I, \flat, \sharp\right]} f(x)~=~\int_{\R^\N} f(y)\Lambda_{\t j~\left[I, \flat, \sharp\right]} (x,y) dy,
	\\\\ \ds
	\Lambda_{\t j~\left[I, \flat, \sharp\right]}(x,y)~=~
	\int_{\R^\N} e^{2\pi\i \big[\Phi(x,\xi)-y\cdot\xi \big]}\Delta_{\t j~\left[I, \flat, \sharp\right]}(\xi)\phi_j(\xi)\sigma(x,\xi)d\xi
\end{array}
\eeq
for every $j\ge0$ where $\Delta_{\t j~\left[I, \flat, \sharp\right]}$ is defined in (\ref{Delta_t j}).
\begin{remark} \label{rmk:II,III=0}
	Suppose
	$II\cup III=\emptyset$ so that $I=\{2,\ldots,n\}$. We have 
	\bel{Delta, delta}
	\Delta_{\t j~\left[I, \flat, \sharp\right]}(\xi)~=~ \prod_{i=2}^n \delta_{t_i}(\xi)~=~\delta_\t(\xi)
	\eeq
	as defined in (\ref{delta_t}).
	In this case, we write 
	\bel{Case Two terms}
	\F^\triangle_{\t j~\left[I, \flat, \sharp\right]}~=~\F^\triangle_{\t j},\qquad \Lambda_{\t j~\left[I, \flat, \sharp\right]}~=~\Lambda_{\t j}.
	\eeq
\end{remark}

Denote $\Q_r\subset\R^\N$ for $0<r<1$, so-called the {\it region of influence} associated to $\F^\triangle_{\t j}$, satisfying
\bel{Q norm}
\vol\{\Q_r\}~\leq~\C~r.
\eeq
This subset will be explicitly defined in next section.

\section{Decompose $\R^\N$ into geometric cones}\label{sec:geometric}
\setcounter{equation}{0}	
Let $\{2,\ldots,n\}=I\cup II\cup III$ to be defined  as (\ref{I,II}). With suitable permutations on indices, we assume $1\cup I=\{1,2,\ldots,m\}$. In particular,    $m=1$ if $I=\emptyset$ and $m=n$ for $I=\{2,\ldots,n\}$. 
Let $\M=\N_1+\N_2+\cdots+\N_m$. Moreover,  $\mathds{S}^{\M-1}$  is the unit sphere of  $\xi$-subspace  consisting $(\xi_1,\xi_2,\ldots,\xi_m)^T\in\R^{\N_1}\times\R^{\N_2}\times\cdots\times\R^{\N_m}$.

Given $j>0$,  $\left\{ \xi^\nu_j\right\}_\nu$ is a collection of points  almost equally distributed on  $\mathds{S}^{\M-1}$ having a grid length between $2^{-j/2-1}$ and $2^{-j/2}$:   {\bf (1)} $|\xi^\mu_j-\xi^\nu_j|\ge 2^{-j/2-1}$ for every $\xi^\mu_j\neq\xi^\nu_j$. {\bf (2)} For any $u\in \mathds{S}^{\M-1}$, there is a $\xi^\nu_j$ in the open set $\{\xi\in\mathds{S}^{\M-1}\colon |\xi-u|<2^{-j/2+1}\}$.

We define
\bel{phi^v_j}
\varphi^\nu_j(\xi)~=~{\ds\varphi\Bigg[2^{j/2}\left|{\xi\over |\xi|}-\xi^{\nu}_{j}\right|\Bigg]\over \ds\sum_{\nu\colon \xi^\nu_j\in\mathds{S}^{\M-1}} \varphi\Bigg[2^{j/2}\left|{\xi\over |\xi|}-\xi^{\nu}_{j}\right|\Bigg]}
\eeq
for every 
\bel{U_j}
\xi~\in~\mathcal{U}_j~=~\Bigg\{ \xi\in\R^\N\colon  \sum_{\nu\colon \xi^\nu_j\in\mathds{S}^{\M-1}} \varphi\Bigg[2^{j/2}\left|{\xi\over |\xi|}-\xi^{\nu}_{j}\right|\Bigg]\neq0\Bigg\}.
\eeq
Observe that the support of $\varphi^\nu_j$ is contained in
\bel{Gamma_j}
\Gamma^\nu_j~=~\Bigg\{\xi\in\R^\N\colon \left|{\xi\over |\xi|}-\xi^{\nu}_{j}\right|<2^{-j/2+1}\Bigg\}.
\eeq
{\bf Case One}~~Suppose $II\cap III\neq\emptyset$.
Recall   (\ref{Delta_tj F}). Given $\t$ and $j\ge0$, we have
\bel{KERNEL}
\begin{array}{cc}\ds
	\Lambda_{\t j~\left[I, \flat, \sharp\right]}(x,y)~=~
	\sum_{j/2\leq t_i<j, i\in II}~\Lambda_{\t j~\left[I, II, \sharp\right]}(x,y),
	\\\\ \ds
	\Lambda_{\t j~\left[I, II, \sharp\right]}(x,y)~=~ \int_{\R^\N} e^{2\pi\i \big[\Phi(x,\xi)-y\cdot\xi \big]}\sigma(x,\xi)\phi_j(\xi)\Delta_{\t j~[I,II,\sharp]}(\xi)d\xi,
	\\\\ \ds
	\Delta_{\t j~[I,II,\sharp]}(\xi)~=~\mathfrak{S}^\sharp_j(\xi)\prod_{i\in I} \delta_{t_i}(\xi) \prod_{i\in II} \delta_{t_i}(\xi).
\end{array}
\eeq
where $\phi_j$, $\delta_{t_i}$ and $\mathfrak{S}^\sharp_j$ are defined in (\ref{phi_j}), (\ref{delta_t}) and (\ref{Delta_t j}).
Note that 
\bel{supp flat}
\supp \sum_{j/2\leq t_i<j, i\in II}\prod_{i\in II} \delta_{t_i} ~\subset~\Bigg\{\xi\in\R^\N\colon ~~{|\xi_i|\over |\xi_1|}<2^{-j/2+1},~~i\in II\Bigg\}
\eeq
and
\bel{supp sharp}
\supp\mathfrak{S}^\sharp_j~\subset~\Bigg\{\xi\in\R^\N\colon ~~{|\xi_i|\over |\xi_1|}<2^{-j+1},~~i\in III\Bigg\}.
\eeq
\begin{remark}\label{rm:II III supp}
	 As a geometric consequence of (\ref{supp flat})-(\ref{supp sharp}) , we find
	\bel{supp contain}
	\supp\sum_{j/2\leq t_i<j, i\in II}\Delta_{\t j~[I,II,\sharp]}~\subset~\mathcal{U}_j.
	\eeq
	Moreover, there are at most 
	\bel{terms number}
	\C~2^{j\big({\M-1\over 2}\big)}\prod_{i\in I} 2^{-t_i \N_i}
	\eeq
	many $\nu$'s for which $\xi^\nu_j\in\mathds{S}^{\M-1}\cap\supp\sum_{j/2\leq t_i<j, i\in II}\Delta_{\t j~[I,II,\sharp]}$.
\end{remark}

Let $\varphi^\nu_j$  defined in  (\ref{phi^v_j})-(\ref{U_j}). From (\ref{KERNEL}), we write
\bel{Lambda_tj sum}
\begin{array}{cc}\ds
	\Lambda_{\t j~\left[I, II, \sharp\right]}(x,y)~=~\sum_{\nu\colon \xi^\nu_j\in\mathds{S}^{\M-1}} ~\Lambda^\nu_{\t j~\left[I, II, \sharp\right]}(x,y),
	\\\\ \ds
	\Lambda^\nu_{\t j~\left[I, II, \sharp\right]}(x,y)~=~
	\int_{\R^\N} e^{2\pi\i \big[\Phi(x,\xi)-y\cdot\xi \big]}\sigma(x,\xi)\phi_j(\xi)\varphi^\nu_j(\xi)\Delta_{\t j~[I,II,\sharp]}(\xi)d\xi.
\end{array}
\eeq

{\bf Case Two} ~~Suppose $II\cup III=\emptyset$ so that $I=\{2,\ldots,n\}$. In this case, we have  $m=n$ and $\M=\N$. Moreover,  $\mathcal{U}_j=\R^\N$ in (\ref{U_j}) where the summation is taking over every $\nu$: $\xi^\nu_j\in\mathds{S}^{\N-1}$.

Recall {\bf Remark \ref{rmk:II,III=0}}. Let $\varphi^\nu_j$ defined in (\ref{phi^v_j}). We have
\bel{Lambda_tj I sum}
\begin{array}{cc}\ds
	\Lambda_{\t j}(x,y)~=~\sum_{\nu\colon\xi^\nu_j\in\mathds{S}^{\N-1}} ~\Lambda^\nu_{\t j}(x,y),
	\\\\ \ds
	\Lambda^\nu_{\t j}(x,y)~=~
	\int_{\R^\N} e^{2\pi\i \big[\Phi(x,\xi)-y\cdot\xi \big]}\sigma(x,\xi)\phi_j(x,\xi)\varphi^\nu_j(\xi)\delta_\t(\xi)d\xi.
\end{array}
\eeq
\begin{remark}\label{rmk:II III=0 supp}
	 There are at most 
	\bel{terms number I}
	\C~2^{j\big({\N-1\over 2}\big)}\prod_{i=2}^n 2^{-t_i \N_i}
	\eeq
	many $\nu$'s such that $\xi^\nu_j\in\mathds{S}^{\N-1}\cap \supp\delta_\t$.
\end{remark}
Given $\xi^\nu_j\in\mathds{S}^{\N-1}$, we consider
\bel{R xi natural}
\hbox{\bf R}^\nu_j~=~\left\{x\in\R^\N~\colon \left|\left(\nabla_\xi\Phi\right)\left(x,\xi^\nu_j\right)\cdot \xi^\nu_j\right|\leq\c 2^{-j},~\left|\left(\nabla_\xi \Phi\right)\left(x,\xi^\nu_j\right)\right|\leq\c 2^{-j/2}\right\}
\eeq
where $\c>0$  is some  constant. 

Define the subset 
\bel{Q natural}
\Q_r~=~\bigcup_{j\colon2^{-j}\leq r} ~\bigcup_{\nu\colon\xi_j^\nu\in\mathds{S}^{\N-1}} \hbox{\bf R}^\nu_j.
\eeq
Each $\hbox{\bf R}^\nu_j$ has a volume bounded by $\C \c^\N2^{-j}2^{-j\left({\N-1\over 2}\right)}$.  There are at most a constant multiple of $2^{j\left({\N-1\over 2}\right)}$ many $\nu$'s in the collection $\left\{ \xi^\nu_j\right\}_\nu$. A direct computation shows 
\bel{Q natural norm}
\begin{array}{lr}\ds
	\vol\{\Q_r\}~\leq~\C~\sum_{j\colon2^{-j}\leq r}~\sum_{\nu\colon\xi_j^\nu\in\mathds{S}^{\N-1}} 2^{-j}2^{-j\left({\N-1\over 2}\right)}
	~\leq~\C~ r.
\end{array}
\eeq

\section{$\L^2$-boundedness of  $\F$}\label{sec:L^2 of F }
\setcounter{equation}{0}

We prove the $\L^2$-estimate of $\F$  by following the lines in {\it 3.1.1}, chapter IX  of Stein \cite{Stein}. 

Consider 
\bel{Sf}
\mathcal{S} f(x)~=~\int_{\R^\N} e^{2\pi\i\Phi(x,\xi)} \omega(x,\xi) f(\xi) d\xi
\eeq 
and 
\bel{S*f}
\mathcal{S}^* f(\xi)~=~\int_{\R^\N} e^{-2\pi\i\Phi(x,\xi)} \bar{\omega}(x,\xi) f(x) dx
\eeq 
where $\omega(x,\xi)$ has a compact support in $x$. Moreover, it satisfies
\bel{sigma x diff}
\left|\partial_x^\alpha\omega(x,\xi)\right|~\leq~\C_\alpha
\eeq
for every multi-index $\alpha$.

By Plancherel's theorem, matters are then reduced to a similar assertion for the operator $\mathcal S$.  Let $\b$  be a small positive constant. We define an {\it narrow cone} as follows: suppose $\xi$ and $\eta$ belong to a same narrow cone and $|\eta|\leq|\xi|$. Write $\eta=r\xi+\eta^\dagger$ for $0\leq r\leq1$ where $\eta^\dagger$ is perpendicular to $\xi$. Then, we have  $|\eta^\dagger|\leq\b r|\xi|$. The value of $\b$ depends on $\Phi$.
Clearly, every $\mathcal{S}$ or $\mathcal{S}^*$ can be written as a finite sum of  partial operators.  Each one of them has  a symbol  supported on an narrow cone.

We borrow the next result from p.397 in the book of Stein \cite{Stein}. Namely,  
\bel{Phi_x est}
\left|\nabla_x \Big[\Phi(x,\xi)-\Phi(x,\eta)\Big]\right|~\ge~\C_\Phi~|\xi-\eta|
\eeq
whenever $\xi$ and $\eta$ belong to a same narrow cone.

A  direct computation shows
\bel{S*Sf}
\begin{array}{cc}\ds
	\mathcal{S}^*\mathcal{S} f (\xi)~=~\int_{\R^\N} f(\eta)\K(\xi,\eta)d\eta,
	\\\\ \ds
	\K(\xi,\eta)~=~\int_{\R^\N} e^{2\pi\i\big[\Phi(x,\eta)-\Phi(x,\xi)\big]} \omega(x,\eta)\bar{\omega}(x,\xi) dx.
\end{array}
\eeq
Because $\omega(x,\xi)$ has a $x$-compact support, $\K(\xi,\eta)$ in (\ref{S*Sf}) is uniformly bounded.  

By using (\ref{sigma x diff}) and (\ref{Phi_x est}),  
an $N$-fold integration by parts  $w.r.t~x$ shows
\bel{K int by parts}
\begin{array}{lr}\ds
	\left|\K(\xi,\eta)\right|~\leq~\C_N~\left({1\over 1+|\xi-\eta|}\right)^N,\qquad N\ge0.
\end{array}
\eeq
From (\ref{S*Sf}), we have
\bel{L^2 est S*S} 
\begin{array}{lr}\ds
	\left\|\mathcal{S}^*\mathcal{S} f\right\|_{\L^2(\R^\N)}~=~\left\{\int_{\R^\N}\left|\int_{\R^\N} f(\xi-\eta)\K(\xi,\xi-\eta)d\eta\right|^2d\xi\right\}^{1\over 2}\qquad\hbox{\small{$\eta\mt\xi-\eta$}}
	\\\\ \ds~~~~~~~~~~~~~~~~~~~~~
	~\leq~\C~\int_{\R^\N} \left\{\int_{\R^\N} \left|f(\xi-\eta)\right|^2 \Big|\K(\xi,\xi-\eta)\Big|^2 d\xi \right\}^{1\over 2 }d\eta~~~\hbox{\small{by Minkowski integral inequality}}
	\\\\ \ds~~~~~~~~~~~~~~~~~~~~~
	~\leq~\C~\left\| f\right\|_{\L^2(\R^\N)}\int_{\R^\N}  \left({1\over 1+|\eta|}\right)^{\N+1}d\eta\qquad \hbox{\small{by (\ref{K int by parts}) with $N=\N+1$}}
		\\\\ \ds
	~~~~~~~~~~~~~~~~~~~~~~\leq~\C\left\|f\right\|_{\L^2(\R^\N)}.
\end{array}
\eeq

Note that
$
\left\|\mathcal S f \right\|_{\L^2(\R^\N)}^2
~=~\langle \mathcal S f, \mathcal S f\rangle 
~=~ \langle \mathcal S ^*\mathcal Sf,  f\rangle.
$
By Cauchy-Schwartz inequality, we obtain
\bel{S*S L2}
\big|\langle \mathcal S ^*\mathcal Sf,  f\rangle\big|
~\leq~ \big\|\mathcal S^*\mathcal S f \big\|_{\L^2(\R^\N)} \big\|f\big\|_{\L^2(\R^\N)} 
~\leq~\C~\big\|f\big\|_{\L^2(\R^\N)} ^2.
\eeq

Therefore,  for $\sigma\in \S^0_\rho$, we find
\bel{Result Three L2}
\left\| \F f\right\|_{\L^2(\R^\N)} ~\leq~\C~\left\| f\right\|_{\L^2(\R^\N)}.
\eeq

\section{$\H^1\mt\L^1$-boundedness of $\F$}\label{sec:H^1-L^1 of F}
\setcounter{equation}{0}
Let $\F$ defined as (\ref{Ff})-(\ref{nondegeneracy}).  By  singular integral realization, we write 
\bel{F Int}
\F f(x)~=~\int_{\R^\N} f(y) \left\{ \int_{\R^\N} e^{2\pi\i\big[\Phi(x,\xi)-y\cdot\xi\big]}\sigma(x,\xi)d\xi\right\} dy.
\eeq
Denote $a$ to be an $\H^1$-atom: $\supp a\subset\B_r(x_o)$, $|a(x)|\leq|\B_r(x_o)|^{-1}$ and $\ds\int_{\B_r(x_o)}a(x)dx=0$ where $\B(x_o)\subset\R^\N$ is a ball centered on some $x_o$ with radius $r>0$.  
By changing $y\mt y-x_o$ and $x\mt x-x_o$ inside (\ref{F Int}), we can assume $\supp a\subset \B_r\doteq\B_r(0)$ without lose of the generality.

In order to prove (\ref{Result One H}), it is suffice to show
\bel{H^1 est F_ta}
\begin{array}{lr}\ds
\int_{\R^\N} \left|\F a(x)\right|dx~\leq~\C_\rho,\qquad\sigma\in\S^{-{\N-1\over 2}}_\rho.
\end{array}
\eeq 
Denote
$\ds
\left\| f\right\|_{\L^{p_1}\cdots\L^{p_n}\left(\R^{\N_1}\times\cdots\times\R^{\N_n}\right)}=\left\{\int_{\R^{\N_1}}\cdots\left\{\int_{\R^{\N_n}}\left| f(x)\right|^{p_n} dx_n\right\}^{p_{n-1}\over p_n} \cdots d x_1\right\}^{1\over p_1}
$ for
$1<p_i<\infty$,  $ i=1,2,\ldots,n$. 

Let $\sigma\in\S^{-\m}_\rho$ for $0<\m\leq (\N-1)/2$. 
We claim
\bel{F L^2-L^p}
\begin{array}{cc}\ds
\left\| \F f\right\|_{\L^2(\R^\N)}~\leq~\left\| f\right\|_{\L^{p_1}\cdots\L^{p_n}\left(\R^{\N_1}\times\cdots\times\R^{\N_n}\right)},
\qquad
{\rho_i\over \N_i}~=~{1\over 2}-{1\over p_i},\qquad i~=~1,2,\ldots,n.
\end{array}
\eeq
To obtain (\ref{F L^2-L^p}), rewrite $\F f$ 
as
\bel{F rewrite}
\begin{array}{cc}\ds
\F f(x)~=~\int_{\R^\N} e^{2\pi\i \Phi(x,\xi)}  \sigma(x,\xi)\prod_{i=1}^n |\xi_i|^{\rho_i} \Hat{\T f}(\xi)d\xi,
\\\\ \ds
\Hat{\T f}(\xi)~=~\Hat{f}(\xi) \prod_{i=1}^n |\xi_i|^{-\rho_i}.
\end{array}
\eeq
Observe that $\left| \partial_x^\alpha \sigma(x,\xi)\prod_{i=1}^n |\xi_i|^{\rho_i}\right|\leq\C_\alpha$ for every multi-nidex $\alpha$ provided that $\sigma\in\S^{-\m}_\rho$. Plancherel theorem suggests that we show $\T f$ satisfying (\ref{F L^2-L^p}).

As a well known result, the inverse Fourier transform of $\ds\prod_{i=1}^n |\xi_i|^{-\rho_i}$, $0<\rho_i<\N_i, ~i=1,2,\ldots,n$ equals
$\ds
 \prod_{i=1}^n {\pi^{\rho_i} \Gamma(\N_i-\rho_i)\over \pi^{\N_i-\rho_i} \Gamma(\rho_i)} \left({1\over |x_i|}\right)^{\N_i-\rho_i}$ for $ |x_i|>0,~i=1,2,\ldots,n$.
Write $x=(x_i, x'_i)\in\R^{\N_i}\times\R^{\N-\N_i}$, $i=1,2,\ldots,n$.
 By applying Hardy-Littlewood-Sobolev inequality \cite{Hardy-Littlewood}-\cite{Sobolev} respectively in every $\R^{\N_i}, i=1,2,\ldots,n$, we find
\bel{T EST mixnorm}
\begin{array}{lr}\ds
\left\| \T f\right\|_{\L^2(\R^\N)}~\leq~\C_\rho \left\{\int_{\R^\N} \left\{\int_{\R^\N} |f(u)| \prod_{i=1}^n\left({1\over |x_i-u_i|}\right)^{\N_i-\rho_i} du\right\}^2 dx\right\}^{1\over 2}
\\\\ \ds~~~~~~~~~~~~~~~~~~~
~\leq~\C_\rho \left\{\int_{\R^{\N-\N_1}} \left\{\int_{\R^{\N_1}}\left\{\int_{\R^{\N-\N_1}} |f(x_1,u'_1)| \prod_{i=2}^n \left({1\over |x_i-u_i|}\right)^{\N_i-\rho_i} du'_1\right\}^{p_1} dx_1\right\}^{2\over p_1}dx'_1\right\}^{1\over 2}
\\\\ \ds~~~~~~~~~~~~~~~~~~~
~\leq~\C_\rho \left\{\int_{\R^{\N_1}} \left\{\int_{\R^{\N-\N_1}}\left\{\int_{\R^{\N-\N_1}} |f(x_1,u'_1)| \prod_{i=2}^n \left({1\over |x_i-u_i|}\right)^{\N_i-\rho_i} du'_1\right\}^2 dx'_1\right\}^{p_1\over 2}dx_1\right\}^{1\over p_1}
\\ \ds~~~~~~~~~~~~~~~~~~~~~~~~~~~~~~~~~~~~~~~~~~~~~~~~~~~~~~~~~~~~~~~~~~~~~~~~~~~~~~~~~~~~~~~~~~~~~~
\hbox{\small{by Minkowski integral inequality}}
\\ \ds~~~~~~~~~~~~~~~~~~~~~~~~~~~~~~~~~~~~~~~~~~~~~~~~~~~~~~~~~~~~~~~~~~~~~~~~~~~~\vdots
\\ \ds~~~~~~~~~~~~~~~~~~~
~\leq~\C_\rho \left\{\int_{\R^{\N_1}}\cdots\left\{\int_{\R^{\N_n}}\left| f(x)\right|^{p_n} dx_n\right\}^{p_{n-1}\over p_n} \cdots d x_1\right\}^{1\over p_1}.
\end{array}
\eeq
Suppose $\supp a\subset\B_r$ for some $r\ge1$. Note that $\F f(x)$ has a compact support in $x$. By using Schwartz inequality, we find
 \bel{Est r>1}
\begin{array}{lr}\ds
\int_{\R^\N}\left|\F a(x)\right| dx
~\leq~\C~\left\| \F a\right\|_{\L^2(\R^\N)}
~\leq~\C~\left\| a\right\|_{\L^2(\R^\N)}
\\\\ \ds~~~~~~~~~~~~~~~~~~~~~~~
~\leq~\C~r^{\N\big[-1+{1\over 2}\big]}~\leq~\C.
\end{array}
\eeq

Let $\supp a\subset\B_r$ for $0<r<1$. 
By applying Schwartz inequality and (\ref{Q norm}), we find
\bel{Local est}
\begin{array}{lr}\ds
\int_{\Q_r} \left|\F a(x)\right|dx~\leq~\C\left\|\F a\right\|_{\L^2(\R^\N)}~r^{1\over 2}. 
\end{array}
\eeq
From (\ref{Local est}), by using (\ref{F L^2-L^p}) with $\m={\N-1\over2}$,   we have
\bel{Local est 2}
\begin{array}{lr}\ds
\int_{\Q_r} \left|\F a(x)\right|dx~\leq~\C_\rho~\left\| a\right\|_{\L^{p_1}\cdots\L^{p_n}\left(\R^{\N_1}\times\cdots\times\R^{\N_n}\right)} 
r^{1\over 2}
\\\\ \ds~~~~~~~~~~~~~~~~~~~~~~
~\leq~\C_\rho~ r^{-\N}r^{\sum_{i=1}^n{\N_i\over p_i}}~ r^{1\over 2} 
\\\\ \ds~~~~~~~~~~~~~~~~~~~~~~
~=~\C_\rho,\qquad\hbox{\small{$\sum_{i=1}^n{\N_i\over p_i}={\N\over 2}+\m={\N\over 2}+{\N-1\over 2}$}}.
\end{array}
\eeq
We are left to show
\bel{H^1 est F_ta comple}
\begin{array}{lr}\ds
\int_{\R^\N\setminus\Q_r} \left|\F a(x)\right|dx~\leq~\C_\rho,\qquad\sigma\in\S^{-{\N-1\over 2}}_\rho
\end{array}
\eeq 
whenever $\supp a\subset\B_r$ for $0<r<1$. 


Consider
\bel{F_o}
\begin{array}{cc}\ds
 \F_o f(x)~=~\int_{\R^\N} f(y)\Omega_o (x,y) dy,
\qquad
\Omega_o(x,y)~=~
\int_{\R^\N} e^{2\pi\i \big[\Phi(x,\xi)-y\cdot\xi \big]}\phi(\xi)\sigma(x,\xi)d\xi.
\end{array}
\eeq
$\Omega_o(x,y)$ has a $x$-compact support. Moreover, $\supp\phi\subset \{\xi\in\R^\N\colon |\xi|\leq2\}$ implies
\bel{Omega_o L^infty}
\|\Omega_o(x,\cdot)\|_{\L^\infty(\R^\N)}~\leq~\C,\qquad  \sigma\in\S^0_\rho.
\eeq
We clearly have 
\bel{F_o L^1}
\left\| \F_o f\right\|_{\L^1(\R^\N)}~\leq~\C~\left\| f\right\|_{\L^1(\R^\N)},\qquad \sigma\in\S^0_\rho.
\eeq
From now on, our assertion focus on $\F$ with a symbol
\bel{symbol}
\sigma(x,\xi)\left[1-\phi(\xi)\right]~=~\sigma(x,\xi)\sum_{j>0}\phi_j(\xi),\qquad \sigma\in\S^{-{\N-1\over2}}_\rho.
\eeq

Recall (\ref{delta_t})-(\ref{Cone}) and (\ref{Delta1})-(\ref{F tri}). For symmetry reason, it is suffice to prove 
\bel{H^1 est F_ta triangle}
\begin{array}{lr}\ds
	\int_{\R^\N\setminus\Q_r} \left|\F^\triangle a(x)\right|dx~\leq~\C_\rho,\qquad\sigma\in\S^{-{\N-1\over 2}}_\rho,
\end{array}
\eeq 
where $\Q_r\subset\R^\N$  satisfies (\ref{Q norm}) for $0<r<1$.

\v
{\bf Lemma One}~~{\it  Let $\Lambda_{\t j~\left[I, \flat, \sharp\right]}$ defined in (\ref{Delta_tj F}) for $j>0$.
	Suppose $\sigma\in\S^{-{\N-1\over2}}_\rho$. We have
	\bel{Result Size}
	\begin{array}{cc}\ds
		\int_{\R^\N} \left|\Lambda_{\t j~\left[I, \flat, \sharp\right]}(x,y) \right|dx~\leq~\C~ 2^{-j\ve \sum_{i\in II\cup III}\N_i} \prod_{i\in I} 2^{-\N_i t_i/2}
	\end{array}
	\eeq 
	for some $\ve=\ve(\rho)>0$.
	
	Moreover, if $I=\{2,\ldots,n\}$ and $II\cup III=\emptyset$, we have
	\bel{Result Diff}
	\begin{array}{ccc}\ds
		\int_{\R^\N} \left|\Lambda_{\t j}(x,y)-\Lambda_{\t j}(x,0) \right|dx~\leq~\C~ 2^j|y|\prod_{i=2}^n 2^{-\N_i t_i/2}
	\end{array}
	\eeq 
	and
	\bel{Result Q}
	\begin{array}{ccc}\ds
		\int_{\R^\N\setminus \Q_r} \left|\Lambda_{\t j}(x,y) \right|dx~\leq~\C~
		{2^{-j}\over r} \prod_{i=2}^n 2^{-\N_i t_i/2}
	\end{array}
	\eeq 
	for  $|y|\leq r$ whenever $2^j>r^{-1}$.}

\v
Next, we prove (\ref{H^1 est F_ta triangle})  by applying (\ref{Result Size}) and (\ref{Result Diff})-(\ref{Result Q}).

From (\ref{F tri}) and (\ref{Delta_tj F}), we find
\bel{F tri Sum}
\F^\triangle~=~\sum_{I\cup II \cup III=\{2,\ldots,n\}} ~ \sum_{j>0}~\sum_{0\leq t_i<j/2, ~i\in I}~\F^\triangle_{\t j~\left[I,\flat,\sharp\right]}.
\eeq

{\bf Case One}~~Suppose $II\cup III\neq\emptyset$. By using (\ref{Result Size}), we have
\bel{EST ONE}
\begin{array}{lr}\ds
	\int_{\R^\N} \left|\F^\triangle_{\t j~\left[I,\flat,\sharp\right]}  a(x)\right| dx~\leq~\left\| a\right\|_{\L^1(\R^\N)} \int_{\R^\N} \left| \Lambda_{\t j~\left[I, \flat, \sharp\right]}(x,y)\right|dx 
	\\\\ \ds~~~~~~~~~~~~~~~~~~~~~~~~~~~~~~~~~~
	~\leq~\C~ 2^{-j\ve \sum_{i\in II\cup III}\N_i} \prod_{i\in I} 2^{-\N_i t_i/2}. 
\end{array}
\eeq
Together with {\bf Remark \ref{rmk:I,II,III}}, we obtain
\bel{EST ONE SUM}
\begin{array}{lr}\ds
	\sum_{I\cup II \cup III=\{2,\ldots,n\}} ~ \sum_{j>0}~\sum_{0\leq t_i<j/2,~ i\in I}~\int_{\R^\N} \left|\F^\triangle_{\t j~\left[I,\flat,\sharp\right]}  a(x)\right| dx
	\\\\ \ds
	~\leq~\C \sum_{I\cup II \cup III=\{2,\ldots,n\}} ~ \sum_{j>0}~\sum_{0\leq t_i<j/2,~ i\in I}~2^{-j\ve \sum_{i\in II}\N_i} \prod_{i\in I} 2^{-\N_i t_i/2}\qquad\hbox{\small{ by (\ref{EST ONE})}}
	\\\\ \ds
	~\leq~\C_\rho.
\end{array}
\eeq

{\bf Case Two}~~Suppose $II\cup III=\emptyset$ so that $I=\{2,\ldots,n\}$. Recall  (\ref{Delta, delta})-(\ref{Case Two terms}) from {\bf Remark \ref{rmk:II,III=0}}.   We need to handle
\bel{F natural}
\begin{array}{cc}\ds
	{^\natural}\F^\triangle ~=~  \sum_{j>0}~\sum_{0\leq t_i<j/2, ~i=2,\ldots,n}~\F^\triangle_{\t j},
	\\\\ \ds
	\F^\triangle_{\t j} f(x)~=~\int_{\R^\N} f(y)\Lambda_{\t j} (x,y) dy,
	\\\\ \ds
	\Lambda_{\t j}(x,y)~=~
	\int_{\R^\N} e^{2\pi\i \big[\Phi(x,\xi)-y\cdot\xi \big]}\delta_{\t}(\xi)\phi_j(\xi)\sigma(\xi)d\xi.
\end{array}
\eeq
For $2^j\leq r^{-1}$, we write
\bel{F_t cancella}
\begin{array}{lr}\ds
	\F^\triangle_{\t j} a(x)~=~\int_{\R^\N} a(y)\Lambda_{\t j}(x,y)dy
	~=~\int_{\B_r} a(y) \left[\Lambda_{\t j}(x,y)-\Lambda_{\t j}(x,0)\right]dy
\end{array}
\eeq 
because 
$\int_{\B_r} a(y)dy=0$. 

By applying (\ref{Result Diff}), we find
\bel{Norm Est1}
\begin{array}{lr}\ds
	\int_{\R^\N}\left|\F^\triangle_{\t j} a(x)\right|dx
	~\leq~\int_{\B_r} |a(y)|\left\{\int_{\R^\N} \left|\Lambda_{\t j}(x,y)-\Lambda_{\t j}(x,0)\right| dx\right\} dy
	\\\\ \ds~~~~~~~~~~~~~~~~~~~~~~~~~
	~\leq~ \C~ 2^j r \prod_{i=2}^n 2^{-t_i\N_i/2}.
\end{array}
\eeq
By using (\ref{Norm Est1}), we have
\bel{Sum1}
\begin{array}{lr}\ds
	\sum_{j\colon 2^j\leq r^{-1}}~\sum_{0\leq t_i<j/2, ~i=2,\ldots,n}~\int_{\R^\N}\left|\F^\triangle_{\t j}  a(x)\right|dx
	~\leq~\C.
\end{array}
\eeq
For $2^j>r^{-1}$,  by applying (\ref{Result Q}), we find
\bel{Norm Est2}
\begin{array}{lr}\ds
	\int_{\R^\N\setminus\Q_r}\left|\F^\triangle_{\t j}  a(x)\right|dx
	~\leq~\int_{\B_r} |a(y)|\left\{\int_{\R^\N\setminus\Q_r} \left|\Lambda_{\t j}(x,y)\right| dx\right\} dy
	\\\\ \ds~~~~~~~~~~~~~~~~~~~~~~~~~~~~~~
	~\leq~\C~{2^{-j}\over r}\prod_{i=2}^n 2^{-t_i\N_i/2}.
\end{array}
\eeq
By using (\ref{Norm Est2}), we have
\bel{Sum2}
\begin{array}{lr}\ds
	\sum_{j\colon 2^j> r^{-1}}~\sum_{0\leq t_i<j/2, ~i=2,\ldots,n}~\int_{\R^\N\setminus \Q_r}\left|\F^\triangle_{\t j}  a(x)\right|dx
	~\leq~\C.
\end{array}
\eeq
From (\ref{F natural}), (\ref{Sum1}) and (\ref{Sum2}), we conclude (\ref{H^1 est F_ta triangle}).

\section{Proof of Lemma One}\label{sec:Lemma One}
\setcounter{equation}{0}
Let $\{2,\ldots,n\}=I\cup II\cup III$  defined in (\ref{I,II}). Without lose of the generality, we assume $1\cup I=\{1,2,\ldots,m\}$:    $m=1$ if $I=\emptyset$ and $m=n$ for $I=\{2,\ldots,n\}$. 

Recall $\M=\N_1+\N_2+\cdots+\N_m$. $\left\{ \xi^\nu_j\right\}_\nu$ is a collection of points  equally distributed on  $\mathds{S}^{\M-1}$ having a grid length between $2^{-j/2-1}$ and $2^{-j/2}$. 

Denote
\[
\eta=(\eta_{11},\eta^\dagger)^T\in\R\times\R^{\N-1},\qquad \eta^1=(\eta_{11},0)^T \in\R\times\R^{\N-1},\qquad \eta^\nu_j=(1,0)^T \in\R\times\R^{\N-1}.
\]
Given $\nu$ fixed,  assert
\bel{L block}
\xi~=~\L_\nu\eta,\qquad \L_\nu~=~\left[\begin{array}{lr}\ds L_\nu 
	\\ \ds
	~~~~~ Id\end{array}\right]
\eeq
where $L_\nu$ is an $\M\times \M$-orthogonal matrix   with $\det L_\nu=1$. Moreover, 
we require 
$\xi^\nu_j=\L_\nu \eta^\nu_j$.
\v

{\bf Case One}~~Suppose $II\cup III\neq\emptyset$. Let  $\Lambda_{\t j~\left[I, II, \sharp\right]}$ defined  in (\ref{Lambda_tj sum}). Rewrite
\bel{Lambda_tj}
\begin{array}{cc}\ds
	\Lambda_{\t j~\left[I, II, \sharp\right]}(x,y)~=~\sum_{\nu\colon \L_\nu\eta^\nu_j\in\mathds{S}^{\M-1}} ~\Lambda^\nu_{\t j~\left[I, II, \sharp\right]}(x,y),
	\\\\ \ds
	\Lambda^\nu_{\t j~\left[I, II, \sharp\right]}(x,y)~=~
	\int_{\R^\N} e^{2\pi\i \big[\Phi(x,\L_\nu\eta)-y\cdot \L_\nu\eta \big]}\sigma(x,\L_\nu\eta)\phi_j(\L_\nu\eta)\varphi^\nu_j(\L_\nu\eta)\Delta_{\t j~[I,II,\sharp]}(\L_\nu\eta)d\eta
\end{array}
\eeq
where  $\phi_j$, $\varphi^\nu_j$  are defined in  (\ref{phi_j}) and  (\ref{phi^v_j})-(\ref{U_j}). 

Furthermore,  recall $\delta_{t_i}$, $\mathfrak{S}^\sharp_j$ defined in (\ref{delta_t}) and (\ref{Delta_t j}). We have
\bel{Delta_tj I,II}
\begin{array}{lr}\ds
	\Delta_{\t j~[I,II,\sharp]}(\L_\nu \eta)~=~\mathfrak{S}^\sharp_j(\L_\nu\eta)\prod_{i\in I} \delta_{t_i}(\L_\nu \eta) \prod_{i\in II} \delta_{t_i}(\L_\nu \eta)
	\\\\ \ds~~~~~~~~~~~~~~~~~~~~~~
	~=~\prod_{i\in III} 1-\varphi\left[2^{-j+1}{|(\L_\nu\eta)_1|\over|\eta_i|}\right]
	\prod_{i\in I} \delta_{t_i}(\L_\nu \eta) \prod_{i\in II} \delta_{t_i}(\L_\nu \eta).
\end{array}
\eeq
Consider
\bel{Phi split}
\begin{array}{cc}\ds
	\Phi_\nu(x,\eta)~=~\Phi(x,\L_\nu \eta)
	\\\\ \ds
	\Phi_\nu(x,\eta)-y\cdot \L_\nu\eta
	~=~\left[\Big(\nabla_\eta\Phi_\nu\Big)\left(x,\eta_j^\nu\right)-\L_\nu^T y\right]\cdot\eta~+~\Psi_\nu(x,\eta),
	\\\\ \ds
	\Psi_\nu(x,\eta)~=~\Phi_\nu(x,\eta)-\Big(\nabla_\eta\Phi_\nu\Big)\left(x,\eta_j^\nu\right)\cdot\eta.
\end{array}
\eeq
From (\ref{Lambda_tj})-(\ref{Phi split}), we find
\bel{Theta}
\begin{array}{cc}\ds
	\Lambda^\nu_{\t j~\left[I, II, \sharp\right]}(x,y)~=~\int_{\R^N} e^{2\pi\i\left[\Big(\nabla_\eta\Phi_\nu\Big)\left(x,\eta_j^\nu\right)-\L_\nu^T y\right]\cdot\eta}\Theta^\nu_{\t j~\left[I, II, \sharp\right]}(x,\eta)d\eta,
	\\\\ \ds
	\Theta^\nu_{\t j~\left[I, II, \sharp\right]}(x,\eta)~=~e^{2\pi\i\Psi_\nu(x,\eta)}\sigma(x,\L_\nu\eta)\phi_j(\L_\nu\eta)\varphi^\nu_j(\L_\nu\eta)\Delta_{\t j~[I,II,\sharp]}(\L_\nu\eta).
\end{array}
\eeq
Define a differential operator 
\bel{D}
\begin{array}{lr}\ds
	\D~=~I+2^{2j}\partial^2_{\eta_{11}} +2^j\sum_{\ell=2}^{\N_1} \partial^2_{\eta_{1\ell}} 
	+ \sum_{i\in I} 2^j\Delta_{\eta_i}
	+\sum_{i\in II}2^{2(j-t_i)}\Delta_{\eta_i}+\sum_{i\in III} \Delta_{\eta_i}.
\end{array}
\eeq
Let $\sigma\in\S^{-{\N-1\over 2}}_\rho$.
Given $j>0$ and $\t=(t_1,t_2,\ldots,t_n)$, we aim to show
\bel{Theta Diff Ineq}
\left|\D^N \Theta^\nu_{\t j~\left[I, II, \sharp\right]}(x,\eta)\right|~\leq~\C_N~2^{-j\ve\sum_{i\in II\cup III}\N_i}2^{-j\left({\M-1\over 2}\right)}\prod_{i\in I}2^{t_i\big({\N_i\over 2}\big)}\prod_{i\in II}2^{-(j-t_i)\big({\N_i\over 2}\big)}
\eeq
for every $N\ge0$ and some $\ve=\ve(\rho)>0$.

{\bf 1.} Recall $\varphi^\nu_j$  defined in  (\ref{phi^v_j})-(\ref{U_j}) of which  $\supp\varphi^\nu_j\subset\Gamma^\nu_j$ is defined in (\ref{Gamma_j}). We find
\bel{eta size}
2^{j-1}~\leq~|\eta_{11}|~\leq~2^{j+1},\qquad |\eta^\dagger|~\leq~ \C 2^{j/2}
\eeq
whenever $\L_\nu \eta\in\Gamma_j^\nu\cap \left\{2^{j-1}\leq|\eta|\leq2^{j+1}\right\}$.

A direct computation shows
\bel{nu Diff est}
\begin{array}{cc}\ds
	\left|\p_\eta^\alpha \left[\varphi_j^{\nu}\left(\L_\nu\eta\right)\right]\right|~\leq~\C_{\alpha} ~2^{|\alphaup| j/2}|\eta|^{-|\alphaup|}
\end{array}
\eeq
for every multi-index $\alpha$. Moreover, we have
\bel{deri computation 1}
\begin{array}{lr}\ds
	{\p\over \p \eta_{11}}{\eta_{11}\over |\eta|}~=~{1\over |\eta|}-{\eta_{11}^2\over |\eta|^3}~=~
	{1\over |\eta|^3} |\eta^\dagger|^2,
	\qquad
	{\p\over \p \eta_{11}}{\eta^\dagger\over |\eta|}~=~-{\eta_{11}\eta^\dagger\over |\eta|^3}.
\end{array}
\eeq
By using (\ref{deri computation 1}) and taking into account $\eta_{11}\sim2^j$ and $\eta^\dagger\lesssim2^{j/2}$, we find
\bel{deri eta norm 1}
\left| {\p\over \p \eta_{11}}{\eta\over |\eta|}\right|~\sim~2^{j/2}|\eta|^{-2}~\sim~2^{-j/2}|\eta|^{-1}.
\eeq
Note that $\partial_\eta \varphi^\nu_j(\L_\nu \eta)=0$ whenever $\left|{\eta\over |\eta|}-\eta^\nu_j\right|\leq2^{-j/2}$. 
From direct computation and by using
(\ref{deri eta norm 1}), we further have
\bel{nu Diff est 1}
\begin{array}{cc}\ds
	\left|\p_{\eta_{11}}^N \left[\varphi_j^\nu \left(\L_\nu\eta\right)\right]\right|~\leq~\C_{N} ~|\eta|^{-N},\qquad N\ge0.
\end{array}
\eeq
{\bf 2.}~~Recall $\Psi_\nu(x,\eta)~=~\Phi_\nu(x,\eta)-\Big(\nabla_\eta\Phi_\nu\Big)\left(x,\eta_j^\nu\right)\cdot\eta$ as shown in (\ref{Phi split}). We claim
\bel{d Est Psi}
\left|\p_\eta^\alpha \Psi_\nu(x,\eta)\right|~\leq~\C_\alpha~2^{-j\alpha_{11}}2^{-(j/2)\big[|\alpha|-\alpha_{11}\big]},\qquad \L_\nu \eta\in\Gamma_j^\nu\cap \left\{2^{j-1}\leq|\eta|\leq2^{j+1}\right\}
\eeq
for every multi-index $\alpha$.

To show (\ref{d Est Psi}),  we follow the lines in
{\bf 4.5}, chapter IX of Stein \cite{Stein}.
Note that $\Psi_\nu(x,\eta)$ is homogeneous of degree $1$ in $\eta$: $\Psi_\nu(x,r\eta)=r\Psi_\nu(x,\eta),r>0$.  We have
\bel{Psi est1}
\left|\partial_\eta^\alpha \Psi_\nu(x,\eta)\right|~\leq~\C_\alpha~|\eta|^{1-|\alpha|}
\eeq
for every multi-index $\alpha$.

Indeed, $\partial_\eta^\alpha \Psi_\nu(x,r\eta)=r^{|\alpha|}\partial_\gamma^\alpha\Psi_\nu(x,\gamma)$ for $\gamma=r\eta$. On the other hand, $\partial_\eta^\alpha \Psi_\nu(x,r\eta)=\partial_\eta^\alpha\left[r\Psi_\nu(x,\eta)\right]=r\partial_\eta^\alpha\Psi_\nu(x,\eta)$. Choose $r=|\eta|^{-1}$. We find $\partial_\eta^\alpha\Psi_\nu(x,\eta)=|\eta|^{1-|\alpha|} \partial_\gamma^\alpha\Psi_\nu(x,\gamma)$ where $|\gamma|=1$.

Suppose $|\alpha|-\alpha_{11}\ge2$. From (\ref{eta size}) and (\ref{Psi est1}), we have
\bel{Psi est2}
\begin{array}{lr}\ds
	\left|\partial_\eta^\alpha \Psi_\nu(x,\eta)\right|~\leq~\C_\alpha~2^{-j\big(|\alpha|-1\big)}~=~\C_\alpha~2^{-j\alpha_{11}}2^{-j\big[|\alpha|-\alpha_{11}-1\big]} 
	\\\\ \ds~~~~~~~~~~~~~~~~~~~~~~~~~~~~~~~~~~~~~~~~~~~~~~~~
	~\leq~\C_\alpha~2^{-j\alpha_{11}}2^{-(j/2)\big[|\alpha|-\alpha_{11}\big]}. 
\end{array}
\eeq
Next, consider $|\alpha|-\alpha_{11}=0$ or $1$. Recall  that $\Phi(x,\xi)$ is homogeneous of degree $1$ in $\xi$. Write $\ds\Phi(x,\xi)=\int_0^1 {d\over dr}\left[\Phi(x,r\xi)\right] dr$. By integration by parts $w.r.t~ r$ and taking into account that $\Phi(x,r\xi)=r\Phi(x,\xi)$, we find
$\Phi(x,\xi)=\nabla_\xi\Phi(x,\xi)\cdot\xi$. This together with the identity 
\bel{xi eta iden}
\L_\nu^T \nabla_\xi \Phi(x,\xi)~=~\nabla_\eta \left[\Phi(x,\L_\nu \eta)\right],\qquad \xi=\L_\nu \eta
\eeq
imply
\[
\Psi_\nu(x,\eta)~=~\nabla_\eta\Phi_\nu(x,\eta)\cdot\eta-\Big(\nabla_\eta\Phi_\nu\Big)\left(x,\eta_j^\nu\right)\cdot\eta.
\]
Note that $(\nabla_\eta\Phi_\nu)(x,\eta^1)=(\nabla_\eta\Phi_\nu)(x,\eta^\nu_j)$ because $\nabla_\eta\Phi_\nu(x, \eta)$ is homogeneous of degree $0$ in $\eta$.  
Therefore, we find $\partial_{\eta_{11}}\Psi_\nu(x,\eta^1)=0$.
A direct computation shows
\bel{p_eta_1 N}
\begin{array}{lr}\ds
	\left( \nabla_\eta \Psi_\nu\right)(x,\eta^1)~=~0,\qquad 
	\Big(\partial_{\eta_{11}}^N \nabla_{\eta^\dagger}\Psi_\nu\Big)(x,\eta^1)
	~=~ \Big(\nabla_{\eta^\dagger}\partial_{\eta_{11}}^N \Psi_\nu\Big)(x,\eta^1)~=~0,\qquad N\ge0.
\end{array}
\eeq 
By writing out  the Taylor expansion of $\partial_{\eta_{11}}^N \Psi_\nu(x,\eta)$ and $\nabla_{\eta^\dagger}\partial_{\eta_{11}}^N \Psi_\nu(x,\eta)$  in the $\eta^\dagger$-subspace and using $\Big(\nabla_{\eta^\dagger}\partial_{\eta_{11}}^N \Psi_\nu\Big)(x, \eta^1)=0$ from (\ref{p_eta_1 N}), we find
\bel{p_eta_1 N norm}
\partial_{\eta_{11}}^N \Psi_\nu(x,\eta)~=~ \O\left(|\eta^\dagger|^2|\eta|^{-N-1}\right),\qquad  
\nabla_{\eta^\dagger} \partial_{\eta_{11}}^N \Psi_\nu(x,\eta)~=~ \O\left(|\eta^\dagger||\eta|^{-N-1}\right)
\eeq
for every $N\ge0$.

By putting together (\ref{eta size}) and (\ref{p_eta_1 N norm}), we  have 
\bel{p_eta_1 N Est}
\left|\partial_{\eta_{11}}^N \Psi_\nu(x,\eta)\right|~\leq~\C_N  2^{-j N},\qquad \left|\nabla_{\eta^\dagger}\partial_{\eta_{11}}^N \Psi_\nu(x,\eta)\right|~\leq~\C_N  2^{-j N}2^{-j/2},\qquad N\ge0.
\eeq

{\bf 3.}~Let $\phi_j$ defined in (\ref{phi_j}). We find
$\left|\partial^\alpha_\eta \phi_j(\L_\nu \eta)\right|\leq\C_\alpha2^{-j|\alpha|}$
for every multi-index $\alpha$. Moreover, the support of $\phi_j(\L_\nu\eta)$ is contained in the dyadic shell: $\{2^{j-1}\leq|\eta|\leq2^{j+1}\}$.

Let $\Delta_{\t j~[I,II,\sharp]}$ defined in (\ref{Delta_tj I,II}). Suppose $\sigma\in\S^{-{\N-1\over 2}}_\rho$. We aim to show
\bel{Ineq Term}
\begin{array}{lr}\ds
	\left|\p_\eta^\alpha \left[\sigma(x,\L_\nu\eta)\Delta_{\t j~[I,II,\sharp]}(\L_\nu\eta)\right] \right|
	~\leq~\C_\alpha~2^{-j\ve\sum_{i\in II\cup III}\N_i}2^{-j\left({\M-1\over 2}\right)}\prod_{i\in I}2^{t_i\big({\N_i\over 2}\big)}\prod_{i\in II}2^{-(j-t_i)\big({\N_i\over 2}\big)}
	\\\\ \ds~~~~~~~~~~~~~~~~~~~~~~~~~~~~~~~~~~~~~~~~~~~~~~~~~~~~~~
	2^{-j \alpha_{11}} 2^{-(j/2)\big[\sum_{\ell=2}^{\N_1}\alpha_{1\ell}+\sum_{i=2}^m |\alpha_i|\big]}\prod_{i\in II} 2^{-(j-t_i)|\alpha_i|}
\end{array}
\eeq
for every multi-index $\alpha$ whenever $\L_\nu \eta\in\Gamma_j^\nu\cap \left\{2^{j-1}\leq|\eta|\leq2^{j+1}\right\}$.

Recall (\ref{Class}).  $\sigma\in\S^{-{\N-1\over 2}}_\rho$ satisfies
\bel{m norm}
\begin{array}{cc}\ds
	\left| \partial_\xi^\alpha\sigma(x,\xi)\right|~\leq~\C~ \prod_{i=1}^n \left({1\over 1+|\xi_i|}\right)^{\rho_i+|\alpha_i|},
	\\  
	{\N_i-1\over 2}<\rho_i<{\N_i\over 2},\qquad i~=~1,2,\ldots,n,\qquad \rho_1+\rho_2+\cdots+\rho_n~=~{\N-1\over 2}.
\end{array}
\eeq
From (\ref{m norm}), we further have
\bel{m norm again}
\begin{array}{cc}\ds
	\left|\sigma(x,\xi)\right|~\leq~\C~ \left({1\over 1+|\xi_1|}\right)^{{\N_1-1\over 2}+\ve_1}\prod_{i=2}^n \left({1\over 1+|\xi_i|}\right)^{{\N_i\over 2}-\ve_i},
\end{array}
\eeq
for $0<\ve_i<{1\over 2}, i=1,2,\ldots,n$ and $\ve_1=\ve_2+\cdots+\ve_n$.

Suppose $\xi\in\supp \Delta_{\t j~[I,II,\sharp]}\cap\{2^{j-1}\leq|\xi|\leq2^{j+1}\}$. We find
\bel{xi_i norms}
|\xi_1|\sim2^j,\qquad |\xi_i|\sim2^{j-t_i}, ~~~~i\in I\cup II,\qquad |\xi_i|\lesssim1,~~~~i\in III.
\eeq
By bringing (\ref{xi_i norms}) to (\ref{m norm again}), we find
\bel{m norm j}
\begin{array}{lr}\ds
	\left|\sigma(x,\xi)\right|~\leq~\C~ 2^{-j \big[{\N_1-1\over 2}+\ve_1\big]} \prod_{i\in I} 2^{-(j-t_i) \big[{\N_i\over 2}-\ve_i\big]} \prod_{i\in II} 2^{-(j-t_i) \big[{\N_i\over 2}-\ve_i\big]}
	\\\\ \ds~~~~~~~~~~~~~
	~=~\C~2^{-j \big[\ve_1-\sum_{i\in I} \ve_i\big]} 2^{-j\big({\M-1\over 2}\big)} \prod_{i\in I} 2^{t_i \big[{\N_i\over 2}-\ve_i\big]} \prod_{i\in II} 2^{-(j-t_i) \big[{\N_i\over 2}-\ve_i\big]}
	\\\\ \ds~~~~~~~~~~~~~
	~\leq~\C~2^{-j \big[\ve_1-\sum_{i\in I} \ve_i\big]} 2^{-j\big({\M-1\over 2}\big)} \prod_{i\in I} 2^{t_i \big({\N_i\over 2}\big)} \prod_{i\in II} 2^{-(j-t_i) \big[{\N_i\over 2}-\ve_i\big]}
	\\\\ \ds~~~~~~~~~~~~~
	~=~\C~2^{-j \big[\ve_1-\sum_{i\in I} \ve_i\big]} \prod_{i\in II} 2^{(j-t_i) \ve_i} ~2^{-j\big({\M-1\over 2}\big)} \prod_{i\in I} 2^{t_i \big({\N_i\over 2}\big)} \prod_{i\in II} 2^{-(j-t_i) \big({\N_i\over 2}\big)}
	\\\\ \ds~~~~~~~~~~~~~
	~\leq~\C~2^{-j \big[\ve_1-\sum_{i\in I} \ve_i\big]} \prod_{i\in II} 2^{j \ve_i/2} ~2^{-j\big({\M-1\over 2}\big)} \prod_{i\in I} 2^{t_i \big({\N_i\over 2}\big)} \prod_{i\in II} 2^{-(j-t_i) \big({\N_i\over 2}\big)}
	\\\\ \ds~~~~~~~~~~~~~
	~=~\C~2^{-j \big[\ve_1-\sum_{i\in I} \ve_i-{1\over 2}\sum_{i\in II}\ve_i\big]} ~2^{-j\big({\M-1\over 2}\big)} \prod_{i\in I} 2^{t_i \big({\N_i\over 2}\big)} \prod_{i\in II} 2^{-(j-t_i) \big({\N_i\over 2}\big)}
	\\\\ \ds~~~~~~~~~~~~~
	~=~2^{-j\ve\sum_{i\in II\cup III}\N_i} ~2^{-j\big({\M-1\over 2}\big)} \prod_{i\in I} 2^{t_i \big({\N_i\over 2}\big)} \prod_{i\in II} 2^{-(j-t_i) \big({\N_i\over 2}\big)}
\end{array}
\eeq
where $\ve= \big[\ve_1-\sum_{i\in I} \ve_i-{1\over 2}\sum_{i\in II}\ve_i\big]/ \sum_{i\in II\cup III}\N_i>0$.

Recall $\delta_{t_i}, i=1,2,\ldots,n$ defined in (\ref{delta_t}) satisfying the differential inequality in (\ref{delta_l Diff Ineq}). Moreover, 
$\mathfrak{S}^\sharp_j$ defined in (\ref{Delta_t j}) satisfies the differential inequality in (\ref{delta_j Diff Ineq}).

Recall (\ref{Delta_tj I,II}).  For every multi-index $\alpha$, we have
\bel{Delta_tj I,II Diff}
\begin{array}{lr}\ds
	\left|\partial_\xi^\alpha \Delta_{\t j~[I,II,\sharp]}(\xi)\right|~=~\left| \partial_\xi^\alpha\left[\mathfrak{S}^\sharp_j(\xi)\prod_{i\in I} \delta_{t_i}(\xi) \prod_{i\in II} \delta_{t_i}(\xi)\right]\right|
	\\\\ \ds~~~~~~~~~~~~~~~~~~~~~~~~~
	~\leq~\C_\alpha~|\xi_1|^{-|\alpha_1|}\left[2^{-j}|\xi_1|\right]^{-\sum_{i\in III}|\alpha_i|} \prod_{i\in I \cup II} |\xi_i|^{-|\alpha_i|}.
\end{array}
\eeq

Let $\eta=(\eta_{11},\eta',\eta'')^T\in\R\times\R^{\M-1}\times\R^{\N-\M}$. Write out
\bel{matrix indices}
\begin{array}{cc}\ds
	\xi_{i\ell}~=~a_{i\ell}\eta_{11}+\O(1)\cdot \eta',\qquad \ell=1,\ldots,\N_i,\qquad i=1,2,\ldots,m=1\cup I,
	\\\\ \ds
	\xi_{i\ell}~=~\eta_{i\ell},\qquad \ell=1,\ldots,\N_i,\qquad i\in II\cup III
\end{array}
\eeq
where $a_{i\ell}$ is the entry on the ($i+\ell$)-th row and the first column of $\L_\nu$.

Note that $0\leq t_i<j/2$ for $i\in I$. On the other hand, $|\eta'|\leq\C 2^{j/2}$ from (\ref{eta size}).
Consider $\L_\nu\eta\in\Gamma^\nu_j\cap  \supp \Delta_{\t j~[I,II,\sharp]}    \cap\{2^{j-1}\leq|\eta|\leq2^{j+1}\}$.
From (\ref{xi_i norms}) and (\ref{matrix indices}), we must have
\bel{a_il}
|a_{i\ell}|~\leq~\C 2^{-t_i},\qquad \ell=1,\ldots,\N_i,\qquad i\in I.
\eeq
By using the  estimates from (\ref{m norm}) to (\ref{a_il}) and applying the chain rule of differentiation, we obtain (\ref{Ineq Term}). By putting together the results in {\bf 1}-{\bf 3}, we conclude (\ref{Theta Diff Ineq}).
\v
Recall (\ref{Theta}). We have
\[
\Lambda^\nu_{\t j~\left[I, II, \sharp\right]}(x,y)~=~\int_{\R^N} e^{2\pi\i\left[\Big(\nabla_\eta\Phi_\nu\Big)\left(x,\eta_j^\nu\right)-\L_\nu^T y\right]\cdot\eta}\Theta^\nu_{\t j~\left[I, II, \sharp\right]}(x,\eta)d\eta
\]
whereas 
\bel{supp Theta}
\left|\supp \Theta^\nu_{\t j~\left[I, II, \sharp\right]}(x,\eta)\right|~\leq~\C~2^j 2^{j\left({\M-1\over 2}\right)} \prod_{i\in II}2^{(j-t_i)\N_i}.
\eeq
By applying (\ref{Theta Diff Ineq}), an $N$-fold integration by parts $w.r.t$ $\D$ shows
\bel{Lambda v size}
\begin{array}{lr}\ds
	\left|\Lambda^\nu_{\t j~\left[I, II, \sharp\right]}(x,y)\right|~\leq~
	\\\\ \ds
	\int_{\R^\N} \left| \D^N \Theta^\nu_{\t j~\left[I, II, \sharp\right]}(x,\eta)\right|d\eta
	\left\{1+4\pi^2 2^{2j}\left[\Big(\nabla_\eta\Phi_\nu\Big)\left(x,\eta_j^\nu\right)-\L_\nu^T y\right]_{11}^2
	+
	4\pi^2 2^j\sum_{\ell=2}^{\N_1} \left[\Big(\nabla_\eta\Phi_\nu\Big)\left(x,\eta_j^\nu\right)-\L_\nu^T y\right]_{1\ell}^2\right.
	\\ \ds
	+4\pi^2 2^j\sum_{i=2}^{m} \left|\left[\Big(\nabla_\eta\Phi_\nu\Big)\left(x,\eta_j^\nu\right)-\L_\nu^T y\right]_i\right|^2
	\\ \ds
	\left.+4\pi^2 \prod_{i\in II}2^{2(j-t_i)}  \left|\left[\Big(\nabla_\eta\Phi_\nu\Big)\left(x,\eta_j^\nu\right)-\L_\nu^T y\right]_i\right|^2+4\pi^2 \prod_{i\in III}  \left|\left[\Big(\nabla_\eta\Phi_\nu\Big)\left(x,\eta_j^\nu\right)-\L_\nu^T y\right]_i\right|^2
	\right\}^{-N}
	\\\\ \ds
	\leq~\C_{N}~2^{-j\ve\sum_{i\in II\cup III}\N_i}2^{-j\left({\M-1\over 2}\right)}\prod_{i\in I}2^{t_i\big({\N_i\over 2}\big)}\prod_{i\in II}2^{-(j-t_i)\big({\N_i\over 2}\big)}~~2^j 2^{j\left({\M-1\over 2}\right)} \prod_{i\in II}2^{(j-t_i)\N_i}
	\\ \ds~~~~~
	\left\{1+4\pi^2 2^{2j}\left[\Big(\nabla_\eta\Phi_\nu\Big)\left(x,\eta_j^\nu\right)-\L_\nu^T y\right]_{11}^2
	+
	4\pi^2 2^j\sum_{\ell=2}^{\N_1} \left[\Big(\nabla_\eta\Phi_\nu\Big)\left(x,\eta_j^\nu\right)-\L_\nu^T y\right]_{1\ell}^2\right.
	\\ \ds~~~~
	+4\pi^2 2^j\sum_{i=2}^{m} \left|\left[\Big(\nabla_\eta\Phi_\nu\Big)\left(x,\eta_j^\nu\right)-\L_\nu^T y\right]_i\right|^2
	\\ \ds~~~~
	\left.+4\pi^2 \prod_{i\in II}2^{2(j-t_i)}  \left|\left[\Big(\nabla_\eta\Phi_\nu\Big)\left(x,\eta_j^\nu\right)-\L_\nu^T y\right]_i\right|^2+4\pi^2 \prod_{i\in III}  \left|\left[\Big(\nabla_\eta\Phi_\nu\Big)\left(x,\eta_j^\nu\right)-\L_\nu^T y\right]_i\right|^2
	\right\}^{-N}.
	
	
\end{array}
\eeq
Consider a local diffeomorphism  
\bel{local diffeo}
\mathcal{X}_\Phi~\colon~ x~\mt~\left(\L_\nu^T\right)^{-1} \Big(\nabla_\eta\Phi_\nu\Big)\left(x,\eta_j^\nu\right)
\eeq
whose Jacobian is non-zero provided that $\Phi$ satisfies the non-degeneracy condition  in (\ref{nondegeneracy}) on the support of $\sigma(x,\L_\nu\eta)$.  

Denote 
$\mathcal{X}=\mathcal{X}(x)\doteq\left(\L_\nu^T\right)^{-1}\Big(\nabla_\eta\Phi_\nu\Big)(x,\eta_j^\nu)$. 
From (\ref{Lambda v size}) and (\ref{local diffeo}), we have
\bel{INT Size Est}
\begin{array}{lr}\ds
	\int_{\R^\N} \left|\Lambda^\nu_{\t j~\left[I, II, \sharp\right]}(x,y)\right| dx~\leq~
	\\\\ \ds
	\C_N~2^{-j\ve\sum_{i\in II\cup III}\N_i}2^{-j\left({\M-1\over 2}\right)}\prod_{i\in I}2^{t_i\big({\N_i\over 2}\big)}\prod_{i\in II}2^{-(j-t_i)\big({\N_i\over 2}\big)}~~2^j 2^{j\left({\M-1\over 2}\right)} \prod_{i\in II}2^{(j-t_i)\N_i}
	\\ \ds
	\int_{\R^\N} \left\{1+4\pi^2 2^{2j}\left[\mathcal{X}_{11}\right]^2
	+
	4\pi^2 2^j\sum_{\ell=2}^{\N_1} \left[\mathcal{X}_{1\ell}\right]^2+4\pi^2 2^j\sum_{i=2}^{m} \left|\mathcal{X}_{i}\right|^2+
	\right.
	\\ \ds~~~~~~~
	\left.4\pi^2 \prod_{i\in II}2^{2(j-t_i)}  \left|\mathcal{X}_{i}\right|^2+4\pi^2 \prod_{i\in III}  \left|\mathcal{X}_{i}\right|^2 \right\}^{-N}d\mathcal{X}
	\\\\ \ds
	\leq~\C_N~2^{-j\ve\sum_{i\in II\cup III}\N_i}2^{-j\left({\M-1\over 2}\right)}\prod_{i\in I}2^{t_i\big({\N_i\over 2}\big)}\prod_{i\in II}2^{-(j-t_i)\big({\N_i\over 2}\big)}
	\\ \ds~~
	\int_{\R^\N} \left\{1+4\pi^2 \left[\mathcal{Z}_{11}\right]^2
	+
	4\pi^2 \sum_{\ell=2}^{\N_1} \left[\mathcal{Z}_{1\ell}\right]^2+4\pi^2 \sum_{i=2}^{m} \left|\mathcal{Z}_{i}\right|^2+4\pi^2 \prod_{i\in II}  \left|\mathcal{Z}_{i}\right|^2+4\pi^2 \prod_{i\in III}  \left|\mathcal{Z}_{i}\right|^2 \right\}^{-N}d\mathcal{Z},
	\\\\ 
	\mathcal{Z}_{11}=2^j\mathcal{X}_{11},\qquad \mathcal{Z}_{1\ell}=2^{j/2}\mathcal{X}_{1\ell},~~\ell=2,\ldots,\N_1,\qquad \mathcal{Z}_i=2^{j/2}\mathcal{X}_i,~~i=2,\ldots,m
	\\~~~~~~~~~~~~~~~~~~~~~~~~~~~~~~~~
	\mathcal{Z}_i=2^{j-t_i}\mathcal{X}_i,~~i\in II,\qquad \mathcal{Z}_i=\mathcal{X}_i,~~i\in III.
\end{array}
\eeq
By choosing $N$ sufficiently large in (\ref{INT Size Est}), we find
\bel{INT Size}
\int_{\R^\N} \left|\Lambda^\nu_{\t j~\left[I, II, \sharp\right]}(x,y)\right| dx~\leq~\C~2^{-j\ve\sum_{i\in II\cup III}\N_i}2^{-j\left({\M-1\over 2}\right)}\prod_{i\in I}2^{t_i\big({\N_i\over 2}\big)}\prod_{i\in II}2^{-(j-t_i)\big({\N_i\over 2}\big)}.
\eeq
Recall (\ref{Lambda_tj}) and {\bf Remark \ref{rm:II III supp}}. We have
\bel{Int Lambda_tj Norm}
\begin{array}{lr}\ds
	\int_{\R^\N}\left|\Lambda_{\t j~\left[I, II, \sharp\right]}(x,y)\right| dx~\leq~
	\sum_{\nu\colon \L_\nu\eta^\nu_j\in\mathds{S}^{\M-1}} \int_{\R^\N}\left|\Lambda^\nu_{\t j~\left[I, II, \sharp\right]}(x,y)\right| dx
	\\\\ \ds~~~~~~~
	~\leq~\sum_{\nu\colon \L_\nu\eta^\nu_j\in\mathds{S}^{\M-1}} ~2^{-j\ve\sum_{i\in II\cup III}\N_i}2^{-j\left({\M-1\over 2}\right)}\prod_{i\in I}2^{t_i\big({\N_i\over 2}\big)}\prod_{i\in II}2^{-(j-t_i)\big({\N_i\over 2}\big)}\qquad \hbox{\small{by (\ref{INT Size})}}
	\\\\ \ds~~~~~~~
	~\leq~\C~2^{j\big({\M-1\over 2}\big)}\prod_{i\in I} 2^{-t_i \N_i}~2^{-j\ve\sum_{i\in II\cup III}\N_i}2^{-j\left({\M-1\over 2}\right)}\prod_{i\in I}2^{t_i\big({\N_i\over 2}\big)}\prod_{i\in II}2^{-(j-t_i)\big({\N_i\over 2}\big)}
	\qquad
	\hbox{\small{by (\ref{terms number})}}
	\\\\ \ds~~~~~~~
	~=~\C~2^{-j\ve\sum_{i\in II\cup III}\N_i}\prod_{i\in I}2^{-t_i\big({\N_i\over 2}\big)}\prod_{i\in II}2^{-(j-t_i)\big({\N_i\over 2}\big)}.
\end{array}
\eeq
Let $\Lambda_{\t j~\left[I, \flat, \sharp\right]}$ be given as the summation in (\ref{KERNEL}). By using (\ref{Int Lambda_tj Norm}),  we find
\bel{INT KERNEL}
\begin{array}{lr}\ds
	\int_{\R^\N}\left|\Lambda_{\t j~\left[I, \flat, \sharp\right]}(x,y)\right|dx~\leq~
	\sum_{j/2\leq t_i<j, i\in II}\int_{\R^\N}\left|\Lambda_{\t j~\left[I, II, \sharp\right]}(x,y)\right| dx
	\\\\ \ds~~~~~~~~~~~~~~~~~~~~~~~~~~~~~~~~~~~~~
	~\leq~\sum_{j/2\leq t_i<j, i\in II} 2^{-j\ve\sum_{i\in II\cup III}\N_i}\prod_{i\in I}2^{-t_i\big({\N_i\over 2}\big)}\prod_{i\in II}2^{-(j-t_i)\big({\N_i\over 2}\big)}
	\\\\ \ds~~~~~~~~~~~~~~~~~~~~~~~~~~~~~~~~~~~~~
	~\leq~\C~2^{-j\ve\sum_{i\in II\cup III}\N_i}\prod_{i\in I}2^{-t_i\big({\N_i\over 2}\big)}.
\end{array}
\eeq
This is the estimate in (\ref{Result Size}).
\v
{\bf Case Two}~~Suppose $I=\{2,\ldots,n\}$ and $II\cup III=\emptyset$. In this case, we have $m=n, \M=\N$ and $\L_\nu=L_\nu$ as defined in (\ref{L block}).  

Recall (\ref{Lambda_tj I sum}). We have
\bel{Lambda_tj I sum rewrite}
\begin{array}{cc}\ds
	\Lambda_{\t j}(x,y)~=~\sum_{\nu\colon \L_\nu\eta^\nu_j\in\mathds{S}^{\N-1}\cap\supp\delta_\t} ~\Lambda^\nu_{\t j}(x,y),
	\\\\ \ds
	\Lambda^\nu_{\t j}(x,y)~=~
	\int_{\R^\N} e^{2\pi\i \big[\Phi(x,\L_\nu\eta)-y\cdot\L_\nu \eta \big]}\sigma(x,\L_\nu\eta)\phi_j(\L_\nu\eta)\varphi^\nu_j(\L_\nu\eta)\delta_\t(\L_\nu\eta)d\xi
\end{array}
\eeq
where $\delta_\t$ is defined in (\ref{delta_t}). 

Similar to (\ref{Theta}), we write
\bel{Theta I}
\begin{array}{cc}\ds
	\Lambda^\nu_{\t j}(x,y)~=~\int_{\R^n} e^{2\pi\i\big[(\nabla_\eta\Phi_\nu)\left(x,\eta_j^\nu\right)-\L_\nu^T y\big]\cdot\eta}\Theta^\nu_{\t j}(x,\eta)d\eta,
	\\\\ \ds
	\Theta^\nu_{\t j}(x,\eta)~=~e^{2\pi\i\Psi(\eta)}\sigma(x,\L_\nu\eta)\phi_j(\L_\nu\eta)\varphi^\nu_j(\L_\nu\eta)\delta_\t(\L_\nu\eta)
\end{array}
\eeq
where $\Psi$ is given in (\ref{Phi split}). 

Note that $\delta_\t$ is a special case of $\Delta_{\t j~[I,II,\sharp]}$. Let $\D$ be the differential operator defined in (\ref{D}). We have
\bel{Theta Diff Ineq I}
\left|\D^N \Theta^\nu_{\t j}(x,\eta)\right|~\leq~\C_N~2^{-j\left({\N-1\over 2}\right)}\prod_{i=2}^n 2^{t_i\big({\N_i\over 2}\big)},\qquad N\ge0.
\eeq
A repeat estimate of (\ref{Lambda v size}) for $II\cup III=\emptyset$ and $I=\{2,\ldots,n\}$ shows
\bel{Lambda Size I}
\begin{array}{lr}\ds
	\left|\Lambda^\nu_{\t j}(x,y)\right| ~\leq~\C_N~2^{-j\left({\N-1\over 2}\right)}\prod_{i=2}^n 2^{t_i\big({\N_i\over 2}\big)}  ~2^j 2^{j\left({\N-1\over 2}\right)} 
	\\ \ds
	\left\{1+4\pi^2 2^{2j}\left[\Big(\nabla_\eta\Phi_\nu\Big)\left(x,\eta_j^\nu\right)-\L_\nu^T y\right]_{11}^2
	+
	4\pi^2 2^j\sum_{\ell=2}^{\N_1} \left[\Big(\nabla_\eta\Phi_\nu\Big)\left(x,\eta_j^\nu\right)-\L_\nu^T y\right]_{1\ell}^2\right.
	\\ \ds
	\left.+4\pi^2 2^j\sum_{i=2}^n \left|\left[\Big(\nabla_\eta\Phi_\nu\Big)\left(x,\eta_j^\nu\right)-\L_\nu^T y\right]_i\right|^2
	\right\}^{-N},\qquad N\ge0.
\end{array}
\eeq
In analogue to (\ref{INT Size}), we obtain
\bel{INT Size I}
\int_{\R^\N} \left|\Lambda^\nu_{\t j}(x,y)\right| dx~\leq~\C_N~2^{-j\left({\N-1\over 2}\right)}\prod_{i=2}^n 2^{t_i\big({\N_i\over 2}\big)}.
\eeq
Recall {\bf Remark \ref{rmk:II III=0 supp}}. From (\ref{Lambda_tj I sum rewrite}) and (\ref{INT Size I}), we have
\bel{INT Lambda_tj I sum}
\begin{array}{lr}\ds
	\int_{\R^\N}\left|\Lambda_{\t j}(x,y)\right|dx~\leq~\C\sum_{\nu\colon \L_\nu\eta^\nu_j\in\mathds{S}^{\N-1}\cap\supp\delta_\t} 
	2^{-j\left({\N-1\over 2}\right)}\prod_{i=2}^n 2^{t_i\big({\N_i\over 2}\big)}
	\\\\ \ds~~~~~~~~~~~~~~~~~~~~~~~~~~~~
	~\leq~\C ~2^{j\left({\N-1\over 2}\right)}\prod_{i=2}^n 2^{-t_i\N_i}~2^{-j\left({\N-1\over 2}\right)}\prod_{i=2}^n 2^{t_i\big({\N_i\over 2}\big)}~=~\C\prod_{i=2}^n2^{-t_i\big({\N_i\over 2}\big)} .
\end{array}
\eeq
By carrying out the same argument as (\ref{Lambda_tj I sum rewrite})-(\ref{INT Lambda_tj I sum}), we find
\bel{INT Lambda_tj I sum y}
\begin{array}{lr}\ds
	\int_{\R^\N}\left|\nabla_y\Lambda_{\t j}(x,y)\right|dx~\leq~\C~2^j\prod_{i=2}^n2^{-t_i\big({\N_i\over 2}\big)}.
\end{array}
\eeq
This further implies 
\bel{Est2 >} 
\int_{\R^\N} \left|\Lambda_{\t j}(x,y)-\Lambda_{\t j}(x,0)\right| dx~\leq~\C_{\sigma~\Phi}~2^j|y|~\prod_{i=2}^n2^{-t_i\big({\N_i\over 2}\big)}.
\eeq

Recall the region of influence $\Q_r$, $0<r<1$ defined in (\ref{R xi natural})-(\ref{Q natural}). 
Let $k\in\Z$ and $2^{k-1}< r^{-1}<2^k$. 
Given $\xi^\nu_j$, $j\ge k$, there exists a $\xi^\mu_k\in \left\{\xi_k^\mu\right\}_\mu\subset\mathds{S}^{\N-1}$ such that $|\xi_j^\nu-\xi_k^\mu|\leq 2^{-k/2}$. 
Suppose $x\in\R^\N\setminus\Q_r$, we must have
\bel{Condition k}
\left|\left(\nabla_\xi\Phi\right)\left(x,\xi^\mu_k\right)\cdot\xi^\mu_k\right|~>~\c 2^{-k}\qquad\hbox{or}\qquad 
\left|\left(\nabla_\xi \Phi\right)\left(x,\xi^\mu_k\right)\right|~>~\c 2^{-k/2}.
\eeq 
Denote $\xi^\mu_k=\L_\nu \eta^\mu_k$. Because $|\eta^\nu_j|=|(\eta^\nu_j)_{11}|=1$, we find 
\bel{eta^mu_k}
\begin{array}{cc}\ds
	1-2^{-k/2}~<~\left|\left(\eta^\mu_k\right)_{11}\right|~\leq~1\qquad\hbox{and}\qquad \left|\left(\eta^\mu_k\right)_{1\ell}\right|~<~2^{-k/2},\qquad \ell=2,\ldots,\N_1,
	\\\\ \ds
	\left|\left(\eta^\mu_k\right)_{i\ell}\right|~<~2^{-k/2},\qquad \ell=1,2,\ldots,\N_i,\qquad i=2,\ldots,n.
\end{array}
\eeq 
Moreover, 
$\left(\nabla_\xi \Phi\right)\left(x,\xi^\mu_k\right)\cdot\xi^\mu_k=\left(\nabla_\eta \Phi_\nu\right) \left(x, \eta^\mu_k\right)\cdot\eta^\mu_k$.
The first inequality in (\ref{Condition k}) together with (\ref{eta^mu_k}) imply
\bel{condition k}
\begin{array}{lr}\ds
	\Big|\left(\partial_{\eta_{11}}\Phi_\nu\right)\left(x,\eta_k^\mu\right)\Big|~>~\left[1-{1\over \sqrt{2}}\right]\c 2^{-k}\qquad\hbox{or}
	\\\\ \ds
	\sum_{\ell=2}^{\N_1} \Big|\left(\partial_{\eta_{1\ell}}\Phi_\nu\right)\left(x,\eta_k^\mu\right)\Big|+
	\sum_{i=2}^n\sum_{\ell=1}^{\N_i} \Big|\left(\partial_{\eta_{i\ell}}\Phi_\nu\right)\left(x,\eta_k^\mu\right)\Big|~>~ \c 2^{-k/2}.
\end{array}
\eeq
Consider
\bel{nabla Phi diff}
\begin{array}{lr}\ds
	\left(\partial_{\eta_{11}}\Phi_\nu\right)\left(x,\eta_k^\mu\right)-\left(\partial_{\eta_{11}}\Phi_\nu\right)\left(x,\eta_j^\nu\right)
	~=~ \left(\nabla_\eta\partial_{\eta_{11}}\Phi_\nu\right)\left(x,\eta^\nu_j\right)\cdot\left( \eta_k^\mu- \eta_j^\nu\right)+\O(1)  \left|\eta_k^\mu- \eta_j^\nu\right|^2
	\\\\ \ds~~~~~~~~~~~~~~~~~~~~~~~~~~~~~~~~~~~~~~~~~~~~~~~~~~~~~~~
	~=~ \left(\partial_{\eta_{11}}\nabla_\eta\Phi_\nu\right)\left(x, \eta^\nu_j\right)\cdot\left( \eta_k^\mu- \eta_j^\nu\right)+\O(1)  \left|\eta_k^\mu- \eta_j^\nu\right|^2. 
\end{array}
\eeq
Geometrically, for every $\L_\nu\eta\in\Gamma^\nu_j$, the angle between $\eta$ and $\eta^1=(\eta_{11},0)\in\R\times\R^{\N-1}$ is bounded by $ \arcsin\Big(2^{-j/2+1}\Big)$.
Denote $r=|\eta|$. We have
\bel{radial derivative}
{\p\over \p\eta_{11}}~=~\left({\p r\over \p \eta_{11}}\right){\p\over \p r}+\O\left(2^{-j/2}\right)\cdot\nabla_{\eta^\dagger},\qquad \L_\nu\eta\in\Gamma^\nu_j.
\eeq
Note that $\nabla_\eta\Phi_\nu(x,\eta)$ is homogeneous of degree $0$ in $\eta$. By using (\ref{radial derivative}), we find 
\bel{condition1}
\begin{array}{lr}\ds
	\left|\left(\partial_{\eta_{11}}\Phi_\nu\right)\left(x,\eta_k^\mu\right)-\left(\partial_{\eta_{11}}\Phi_\nu\right)\left(x,\eta_j^\nu\right)\right|~\leq~\C ~\left(2^{-k/2} \right)^2
	~=~\C ~2^{-k}.
\end{array}
\eeq
On the other hand, the mean value theorem implies
\bel{condition2}
\left| \left(\nabla_\eta\Phi_\nu\right)\left(x,\eta_k^\mu\right)-\left(\nabla_\eta\Phi_\nu\right)\left(x,\eta_j^\nu\right)\right|~\leq~\C~ 2^{-k/2}.
\eeq
Suppose $|y|\leq r, 0<r<1$. 
From (\ref{condition k}), (\ref{condition1}) and (\ref{condition2}), by using the triangle inequality and taking into account for $\left|\L_\nu^T y\right|\leq 2^{-k}$, we obtain
\bel{condition jk}
\begin{array}{lr}\ds
	4\pi^22^{2j}\left[\left(\nabla_\eta\Phi_\nu\right)\left(x,\eta_j^\nu\right)-\L_\nu^T y\right]_{11}^2+
	4\pi^2 2^{j}\sum_{\ell=2}^{\N_1} \left[\left(\nabla_\eta\Phi_\nu\right)\left(x,\eta_j^\nu\right)-\L_\nu^T y\right]_{1\ell}^2
	\\ \ds
	+4\pi^2 2^{j}\sum_{i=2}^n \left|\left(\nabla_\eta\Phi_\nu\right)\left(x,\eta_j^\nu\right)-\L_\nu^T y\right|_i^2
	~\ge~2^{j-k}
\end{array}
\eeq
provided that $\c>0$ inside (\ref{condition k}) is large enough.

Moreover, $(\nabla_\xi\Phi)(x,\xi^\mu_k)=\L_\nu(\nabla_\eta\Phi_\nu)(x,\eta^\mu_k)$ because of (\ref{xi eta iden}).
The second inequality in (\ref{Condition k}) implies
$\left| \left(\nabla_\eta\Phi_\nu\right) \left(x,\eta_k^\mu\right)\right|>\c2^{-k/2}$.
Together with (\ref{condition2}), by using the triangle inequality and taking into account for $\left|\L_\nu^T y\right|\leq 2^{-k}$, we find (\ref{condition jk}) again if $\c>0$ is sufficiently large.

Consider $j\ge k$ and $x\in\R^\N\setminus\Q_r$. 
From (\ref{Lambda Size I}) and (\ref{condition jk}), we have 
\bel{Lambda Size I 1-N}
\begin{array}{lr}\ds
	\left|\Lambda^\nu_{\t j}(x,y)\right| ~\leq~\C_N~2^{-j\left({\N-1\over 2}\right)}\prod_{i=2}^n 2^{t_i\big({\N_i\over 2}\big)}~2^{-(j-k)}  ~ 2^j 2^{j\left({\N-1\over 2}\right)} 
	\\ \ds
	\left\{1+4\pi^2 2^{2j}\left[\Big(\nabla_\eta\Phi_\nu\Big)\left(x,\eta_j^\nu\right)-\L_\nu^T y\right]_{11}^2
	+
	4\pi^2 2^j\sum_{\ell=2}^{\N_1} \left[\Big(\nabla_\eta\Phi_\nu\Big)\left(x,\eta_j^\nu\right)-\L_\nu^T y\right]_{1\ell}^2\right.
	\\ \ds
	\left.+4\pi^2 2^j\sum_{i=2}^n \left|\left[\Big(\nabla_\eta\Phi_\nu\Big)\left(x,\eta_j^\nu\right)-\L_\nu^T y\right]_i\right|^2
	\right\}^{1-N}.
\end{array}
\eeq
By using (\ref{Lambda Size I 1-N}) instead of (\ref{Lambda Size I}), repeat the estimates in (\ref{INT Size I})-(\ref{INT Lambda_tj I sum}).
Finally, we arrive at
\bel{Result Q l}
\int_{\R^\N\setminus \Q_r} \left|\Lambda_{\t j}(x,y)\right|dx~\leq~\C~
{2^{-j}\over r} ~ \prod_{i=2}^n 2^{-t_i\big({\N_i\over 2}\big)}.
\eeq

\section{$\H^1\mt\L^1$-boundedness of adjoint operator $\F^*$}\label{sec:H^1-L^1 of F^*}
\setcounter{equation}{0}

Let $\F$ be defined in (\ref{Ff})-(\ref{nondegeneracy}). We find 
\bel{F*}
\begin{array}{lr}\ds
	\F^*f(x)~=~\int_{\R^\N}f(y)\left\{ \int_{\R^\N}e^{2\pi \i\left[ x\cdot \xi-\Phi(y,\xi)\right]}\bar{\sigma}(y,\xi)d\xi\right\}dy.
\end{array}
\eeq

Observe that $\F^*$ does not have a compact support in $x$.

Let $a$ be an $\H^1$-atom. Without lose of the generality, assume $\supp a\subset \B_r\doteq\B_r(0)$. For $  \sigma\in\S^{-{\N-1\over 2}}_\rho,$ we claim that
\bel{F*Result}
\begin{array}{lr}\ds
	\left\| \F^* f\right\|_{\L^1(\R^\N)}~\leq~\C~\left\| f\right\|_{\H^1(\R^\N)}.
\end{array}
\eeq

Recall  $\phi(\xi)$ and  $\F_o$  defined  in (\ref{phi_j}) and  (\ref{F_o}), respectively.
Consider
\bel{F*_o}
\begin{array}{cc}\ds
	\F_o^* f(x)~=~\int_{\R^\N} f(y)\Omega_o^* (x,y) dy,
	\qquad
	\Omega_o^*(x,y)~=~
	\int_{\R^\N} e^{2\pi\i \big[x\cdot\xi-\Phi(y,\xi) \big]}\bar{\phi}(\xi)\bar{\sigma}(y,\xi)d\xi.
\end{array}
\eeq

Let $\ds \Xi=\left\{\nabla_\xi\Phi(y,\xi)\in\R^\N\colon y\in\supp\sigma, \xi\in\mathbb{S}^{\N-1}\right\}$, where $\nabla_\xi\Phi$ is homogeneous of degree $0$ in $\xi$. 
Define
\bel{compact set}
\mathfrak{Q}~=~\left\{x\in\R^\N\colon \dist\left\{ x,\Xi\right\}\leq1+2\diam{\Xi}\right\}.
\eeq
Suppose $x\in\R^\N\setminus\mathfrak{Q}$. There is some $i=1,2,\ldots,\N$ such that 
$\left|x_i-\partial_{\xi_i}\Phi(y,\xi)\right|\sim|x-\nabla_{\xi}\Phi(y,\xi)|$ for all $y\in\supp\bar{\sigma}$ and $\xi\in\R^{\N}$. Moreover, $|x-\nabla_{\xi}\Phi(y,\xi)|\sim|x|$ as $|x|\to\infty$. Define
\bel{D_i adjoint operator}
D_i f~=~(2\pi\i)^{-1}\left[x_i-\partial_{\xi_i}\Phi(y,\xi)\right]^{-1} \partial_{\xi_i} f,\qquad {^T}D_i f~=~-(2\pi\i)^{-1}\partial_{\xi_i} \left\{\left[x_i-\partial_{\xi_i}\Phi(y,\xi)\right]^{-1} f\right\}.
\eeq
Let $\Omega^*_o$ be defined in (\ref{F*_o}). 
By integration by parts, we have
\bel{Kernel int by parts Omega_o}
\begin{array}{lr}\ds
	\Omega^*_o(x,y)~=~
	\int_{\R^\N} e^{2\pi\i\big[x\cdot\xi-\Phi(y,\xi)\big]} {^T}D_i\Bigg\{  \bar{\phi}(\xi)\bar{\sigma}(y,\xi) \Bigg\}d\xi
	\\\\ \ds~~~~~~~~~~~~~
	~=~ (2\pi\i)^{-1}\int_{\R^\N} e^{2\pi\i\big[x\cdot\xi-\Phi(y,\xi)\big]}\left[x_i-\partial_{\xi_i}\Phi(y,\xi)\right]^{-2}\bar{\phi}(\xi)\bar{\sigma}(y,\xi)\partial^2_{\xi_i}\Phi(y,\xi) d\xi
	\\\\ \ds~~~~~~~~~~~~~
	~-~(2\pi\i)^{-1}\int_{\R^\N} e^{2\pi\i\big[x\cdot\xi-\Phi(y,\xi)\big]}
	\left[x_i-\partial_{\xi_i}\Phi(y,\xi)\right]^{-1} \partial_{\xi_i} \left[\bar{\phi}(\xi)\bar{\sigma}(y,\xi) \right]d\xi
	\\\\ \ds~~~~~~~~~~~~~
	~\doteq~\mathcal{U}(x,y)+\mathcal{V}(x,y).
\end{array}
\eeq
Note that $\left|\partial_\xi^\alpha \Phi(x,\xi)\right|\leq\C_\alpha |\xi|^{1-|\alpha|}$ as discussed earlier in section \ref{sec:Lemma One}. Both $\bar{\phi}(\xi)\bar{\sigma}(y,\xi)\partial^2_{\xi_i}\Phi(y,\xi)$ and $\partial_{\xi_i} \left[\bar{\phi}(\xi)\bar{\sigma}(y,\xi)\right]$ are supported inside the ball: $|\xi|\leq2$. Let $\phi_j, j\in\Z$ defined in (\ref{phi_j}). Consider
\bel{Omega_o,1}
\begin{array}{cc}\ds
	\mathcal{U}(x,y)~=~\sum_{j\leq 1} \mathcal{U}_j(x,y),
	\\ \ds
	\mathcal{U}_j(x,y)~=~(2\pi\i)^{-1}\int_{\R^\N} e^{2\pi\i\big[x\cdot\xi-\Phi(y,\xi)\big]}\left[x_i-\partial_{\xi_i}\Phi(y,\xi)\right]^{-2}\phi_j(\xi)\bar{\phi}(\xi)\bar{\sigma}(y,\xi)\partial^2_{\xi_i}\Phi(y,\xi) d\xi
\end{array}
\eeq
and
\bel{Omega_o,2}
\begin{array}{cc}\ds
	\mathcal{V}(x,y)~=~\sum_{j\leq 1} \mathcal{V}_j(x,y),
	\\ \ds
	\mathcal{V}_j(x,y)~=~ (2\pi\i)^{-1}\int_{\R^\N} e^{2\pi\i\big[x\cdot\xi-\Phi(y,\xi)\big]}\left[x_i-\partial_{\xi_i}\Phi(y,\xi)\right]^{-1}\phi_j(\xi) \partial_{\xi_i} \left[\bar{\phi}(\xi)\bar{\sigma}(y,\xi) \right] d\xi.
\end{array}
\eeq
An $N$-fold integration by parts shows
\bel{U_j int by parts}
\mathcal{U}_j(x,y)~=~(2\pi\i)^{-1} \int_{\R^\N} e^{2\pi\i\big[x\cdot\xi-\Phi(y,\xi)\big]}{^T}D_i^N \left\{\left[x_i-\partial_{\xi_i}\Phi(y,\xi)\right]^{-2}\phi_j(\xi)\bar{\phi}(\xi)\bar{\sigma}(y,\xi)\partial^2_{\xi_i}\Phi(y,\xi) \right\}d\xi.
\eeq
From direct computation, we find
\bel{main term norm}
\left| {^T}D_i^N\left\{\left[x_i-\partial_{\xi_i}\Phi(y,\xi)\right]^{-2} \bar{\phi}(\xi)\bar{\sigma}(y,\xi)\phi_j(\xi)\partial^2_{\xi_i}\Phi(y,\xi)\right\}\right|~\leq~\C_N ~\left({1\over 1+|x|}\right)^{N+2} |\xi|^{-N-1}
\eeq
for every $N\ge0$.

Each $\phi_j$ is supported inside the dyadic shell: $\{ 2^{j-1}<|\xi|<2^{j+1}\}$.
From (\ref{U_j int by parts})-(\ref{main term norm}), we have
\bel{kernel j size est}
\begin{array}{lr}\ds
	\left| \mathcal{U}_j(x,y)\right|
	~\leq~\C_N ~\left({1\over 1+|x|}\right)^{N+2}~2^{-j (N+1)} 2^{j\N} ,\qquad j\leq1.
\end{array}
\eeq
Choose $N=0$ if $2^j\leq \left({1\over 1+|x|}\right)$ and $N=\N$ if $ 2^j> \left({1\over 1+|x|}\right)$. From (\ref{Omega_o,1}), we find
\bel{kernel j size Est}
\begin{array}{lr}\ds
	\left| \mathcal{U}(x,y)\right|
	~\leq~\C~\sum_{j\leq1\colon 2^j\leq (1+|x|)^{-1}} \left({1\over 1+|x|}\right)^2 2^{j(\N-1)}+\C\sum_{j\leq1\colon 2^j> (1+|x|)^{-1}} \left({1\over 1+|x|}\right)^{\N+2} 2^{-j}
	\\\\ \ds~~~~~~~~~~~~~~
	~\leq~\C~\left({1\over 1+|x|}\right)^{\N+1}.
\end{array}
\eeq
Next, a similar estimate to (\ref{U_j int by parts})-(\ref{kernel j size Est}) shows
\bel{kernel j size Est'}
\left| \mathcal{V}(x,y)\right|
~\leq~\C~\left({1\over 1+|x|}\right)^{\N+1}.
\eeq

Recall (\ref{Kernel int by parts Omega_o}). From (\ref{kernel j size Est})-(\ref{kernel j size Est'}), we obtain $|\Omega^*_o(x,y)|\leq\C\left({1\over 1+|x|}\right)^{\N+1}$ whenever $x\in\R^\N\setminus \mathfrak{Q}$. 
In fact, $|\Omega^*_o(x,y)|$ is uniformly bounded because $\phi$ is supported inside the ball: $|\xi|\leq2$.
We conclude
\bel{F*_o L^1}
\left\| \F^*_o a\right\|_{\L^1(\mathfrak{Q})}+\left\| \F^*_o a\right\|_{\L^1(\R^\N\setminus\mathfrak{Q})}~\leq~\C~\left\| a\right\|_{\L^1(\R^\N)}.
\eeq

From now on, our assertion focus on $\F^*$ with a symbol in (\ref{symbol}).

Recall (\ref{delta_t})-(\ref{Delta1}).
Let $\phi_j$ defined in (\ref{phi_j}). Consider
\bel{F*tri}
\begin{array}{cc}\ds
	{{\left(\F^\Delta \right)}^*}f(x)~=~\int_{\R^\N} f(y)\left\{\int_{\R^\N} e^{2\pi\i \big[x\cdot\xi-\Phi(y,\xi) \big]} \bar\Delta(\xi)\sum_{j>0}{\bar{\phi}_j(\xi)}\bar{\sigma}(y,\xi)d\xi \right\}dy
\end{array}
\eeq
For symmetry reason, it is suffice to prove 
\bel{H^1 est F*_ta triangle}
\begin{array}{lr}\ds
	\int_{\R^\N} \left|\left(\F^\Delta \right)^*a\right|dx~\leq~\C_\rho,\qquad\sigma\in\S^{-{\N-1\over 2}}_\rho.
\end{array}
\eeq 
Let     $\F^\triangle_{\t j~\left[I, \flat, \sharp\right]}$, $\Lambda_{\t j~\left[I, \flat, \sharp\right]}$, $\F^\Delta$ and  ${^\natural}\F^\Delta$, $\F^\triangle_{\t j}$,  $\Lambda_{\t j}$ be defined in (\ref{Delta_tj F}),  (\ref{F tri Sum}), and (\ref{F natural}) respectively.
Recall (\ref{I,II})-(\ref{S sharp flat}).
We have
\bel{Delta_tj F*}
\begin{array}{cc}\ds
	\left(\F^\triangle_{\t j~\left[I, \flat, \sharp\right]}\right)^* f(x)~=~\int_{\R^\N} f(y)	\Lambda_{\t j~\left[I, \flat, \sharp\right]}^*(x,y) dy,
	\\\\ \ds
	\Lambda_{\t j~\left[I, \flat, \sharp\right]}^*(x,y)~=~
	\int_{\R^\N} e^{2\pi\i \big[x\cdot\xi-\Phi(y,\xi) \big]} \bar\Delta_{\t j~\left[I, \flat, \sharp\right]}(\xi)\bar{\phi}_j(\xi)\bar{\sigma}(y,\xi)d\xi,
	\\\\ \ds
	\left(\F^{\triangle}\right)^*~=~\sum_{I\cup II \cup III=\{2,\ldots,n\}} ~ \sum_{j>0}~\sum_{0\leq t_i<j/2, ~i\in I}~\left(\F^\Delta_{\t j~\left[I,\flat,\sharp\right]}\right)^*
	\\\\ \ds
	~~~~~~~~~~~=~\sum_{I\cup II \cup III=\{2,\ldots,n\}} ~\sum_{t_i\geq 0, ~i\in I}~  \sum_{j>2t_i,~i\in I}~\left(\F^\Delta_{\t j~\left[I,\flat,\sharp\right]}\right)^*
\end{array}
\eeq
for every $j>0$ where $\Delta_{\t j~\left[I, \flat, \sharp\right]}$ is defined in (\ref{Delta_t j}).

\begin{remark}\label{rmk:F*I}
	Recall {\bf Remark \ref {rmk:II,III=0}}.  Suppose
	$II\cup III=\emptyset$ so that $I=\{2,\ldots,n\}$. We have 
	\bel{Delta, delta1}
	\bar\Delta_{\t j~\left[I, \flat, \sharp\right]}(\xi)~=~ \prod_{i=2}^n \bar\delta_{t_i}(\xi)~=~\bar\delta_\t(\xi),
	\eeq
	where $\delta_{\t}$ is defined in (\ref{delta_t}).
	In this case, we write 
	\bel{Case Two terms1}
	\begin{array}{cc}\ds
		\left(\F^\triangle_{\t j~\left[I, \flat, \sharp\right]}\right)^*f(x)~=~\left(\F^\triangle_{\t j}\right)^*f(x)~=~\int_{\R^\N} f(y)	\Lambda_{\t j}^*(x,y) dy,
		\\\\ \ds
	 \Lambda_{\t j}^*(x,y)~=~	\int_{\R^\N} e^{2\pi\i \big[x\cdot\xi-\Phi(y,\xi) \big]} \bar\delta_{\t}(\xi)\bar{\phi}_j(\xi)\bar{\sigma}(y,\xi)d\xi,
		\\\\ \ds
  \left({^\natural}{\F}^{\triangle}\right)^*~=~\sum_{j>0}\left({\F}^{\triangle}_j\right)^*~=~\sum_{t_i \geq 0,~ i=2,\cdots,n} \left({\F}^{\triangle}_{\t}\right)^*,
  \\\\ \ds
  \left({\F}^{\triangle}_j\right)^*~=~\sum_{0\leq t_i<j/2, ~i=2,\cdots,n}~\left(\F^\Delta_{\t j}\right)^*,\qquad  \left({\F}^{\triangle}_{\t}\right)^*~=~\sum_{j>2t_i,~i=2,\cdots,n}~\left(\F^\Delta_{\t j}\right)^*.
	\end{array}
	\eeq
	
\end{remark}

\begin{remark}\label{rmk:result Size2}
	Replacing  $ \Lambda_{\t j~\left[I, \flat, \sharp\right]}$ with $ \Lambda^*_{\t j~\left[I, \flat, \sharp\right]}$ and repeating the processes in
	Section \ref{sec:geometric} and Section \ref{sec:Lemma One},
	the inequality (\ref{Result Size}) still holds.
\end{remark}

{\bf Case One}~~Suppose $II\cup III\neq\emptyset$.  From {\bf Remark \ref{rmk:result Size2}}, we have
\bel{EST ONE1}
\begin{array}{lr}\ds
	\int_{\R^\N} \left|\left(\F^\triangle_{\t j~\left[I, \flat, \sharp\right]}\right)^* a(x)\right| dx~\leq~\left\| a\right\|_{\L^1(\R^\N)} \int_{\R^\N} \left| \Lambda^*_{\t j~\left[I, \flat, \sharp\right]}(x,y)\right|dx 
	\\\\ \ds~~~~~~~~~~~~~~~~~~~~~~~~~~~~~~~~~~~~~~~~
	~\leq~\C~ 2^{-j\ve \sum_{i\in II\cup III}\N_i} \prod_{i\in I} 2^{-\N_i t_i/2}. 
\end{array}
\eeq
Together with {\bf Remark \ref{rmk:I,II,III}}, we obtain
\bel{EST ONE SUM1}
\begin{array}{lr}\ds
	\sum_{I\cup II \cup III=\{2,\ldots,n\}} ~ \sum_{j>0}~\sum_{0\leq t_i<j/2,~ i\in I}~\int_{\R^\N} \left|\left(\F^\triangle_{\t j~\left[I, \flat, \sharp\right]}\right)^*  a(x)\right| dx
	\\\\ \ds
	~\leq~\C \sum_{I\cup II \cup III=\{2,\ldots,n\}} ~ \sum_{j>0}~\sum_{0\leq t_i<j/2,~ i\in I}~2^{-j\ve \sum_{i\in II}\N_i} \prod_{i\in I} 2^{-\N_i t_i/2}\qquad\hbox{\small{ by (\ref{EST ONE})}}
	\\\\ \ds
	~\leq~\C_\rho.
\end{array}
\eeq

{\bf Case Two} ~~Suppose $II\cup III=\emptyset$ so that $I=\{2,\ldots,n\}$. 
Let $\Lambda_{\t j}^*$ be defined in (\ref{Case Two terms1}) for $j>0$,  $0\leq  t_i<j/2,\; i=2,\cdots,n$.  An $N$-fold  integration by parts shows 
\bel{Kernel int by parts Omega_l}
\begin{array}{lr}\ds
	\Lambda^*_{\t j}(x,y)~=~
	\int_{\R^\N} e^{2\pi\i\big[x\cdot\xi-\Phi(y,\xi)\big]} {^T}D_i^N\Bigg\{  \bar{\delta}_\t(\xi)\bar{\phi}_j(\xi)\bar{\sigma}(y,\xi) \Bigg\}d\xi.
\end{array}
\eeq
Recall $\delta_\t$ satisfying the differential inequality in (\ref{delta_l Diff Ineq}).  On the other hand, $\sigma\in\S^{-{\N-1\over2}}_\rho$ satisfies the differential inequality in (\ref{Class}).  For $\xi\in\supp\bar{\delta}_\t\cap\supp\bar{\phi}_j$,  we find $| \xi_1|\sim 2^j, |\xi_i|\sim 2^{j-t_i}, \; i=2,\cdots, n.$  Furthermore, as discussed earlier, we have $\left|\partial_\xi^\alpha \Phi(x,\xi)\right|\leq\C_\alpha |\xi|^{1-|\alpha|}\sim \C_\alpha 2^{j(1-|\alpha|)}$ for every multi-index $\alpha$ and $\xi\in\supp\bar{\phi}_j$.

From a direct computation,  we have 
\bel{Omega*j-norm}
\begin{array}{lr}\ds
	\left| \Lambda^*_{\t j}(x,y)\right| ~\leq~ \C_N~\left(1\over{1+|x|}\right)^N   2^{-(j-\max\limits_{i}{t_i})N}
	2^{j\N} \prod_{i=2}^n2^{-t_i\N_i}
	\\\\ \ds
	~~~~~~~~~~~~~~~~~~\leq~\C~\left(1\over{1+|x|}\right)^{N} 2^{-(j/2)N}2^{j\N}\prod_{i=2}^n2^{-t_i\N_i}
\end{array}
\eeq
whenever $x\in \R^\N\setminus \mathfrak Q.$

By taking $N=2\N+1,$   we find
\bel{Lambda* I norm}
\left| \Lambda^*_{\t j}(x,y)\right| 
~\leq~\C~ 2^{-(j/2)}\prod_{i=2}^n2^{-t_i\N_i}\left(1\over{1+|x|}\right)^{2\N+1}, \qquad  x\in \R^\N\setminus \mathfrak Q.
\eeq

Recall ${{\left({^\natural}\F^\Delta \right)}^*}$ defined in (\ref{Case Two terms}). Clearly,  (\ref{Lambda* I norm}) implies 
\bel{F*ja-norm}
\begin{array}{lr}\ds
	\left\| {{\left({^\natural}\F^\Delta \right)}^*} a\right\|_{\L^1(\R^\N\setminus\mathfrak Q)}
	~\leq~
	\sum\limits_{j>0}~\sum_{0\leq t_i<j/2, ~i=2,\cdots,n}\int_{\R^\N\setminus \mathfrak Q}\left|\Lambda_{\t j}^* (x,y)\right| dx\int_{\R^\N}|a(y)|dy
	\\\\ \ds
	~~~~~~~~~~~~~~~~~~~~~~~~~~~~~~~\leq~\C ~\left\| a\right\|_{\L^1(\R^\N)}.
\end{array}
\eeq

In order to obtain (\ref{F*Result}), we repeat an analogue of estimate from (\ref{Est r>1})-(\ref{H^1 est F_ta comple}).

First, if $\supp a\subset\B_r$ for $r\geq1$,   we have 
\bel{Est* r>1}
\begin{array}{lr}\ds
	\int_{\mathfrak Q}\left|\F^* a(x)\right| dx
	~\leq~\C~\left\| \F^* a\right\|_{\L^2(\R^\N)}
	\qquad \hbox{\small {by ~Schwartz~ inequality}} 
	\\\\ \ds
	~~~~~~~~~~~~~~~~~~~~~~~~
	\leq~\C~\left\| a\right\|_{\L^2(\R^\N)} 
	\qquad   \hbox{\small{ because $\F$  is  bounded on $\L^2(\R^\N)$}}
	\\\\ \ds
	~~~~~~~~~~~~~~~~~~~~~~~
	~\leq~\C~r^{\N\big[-1+{1\over 2}\big]}~\leq~\C.		
\end{array}
\eeq

Next, for $0<r<1,$ the region of influence associated to $\left(\F^\triangle_{\t j~\left[I, \flat, \sharp\right]}\right)^*$ is  modified  as follows.

Note that  $\left\{ \xi^\nu_j\right\}_\nu$ is a collection of points  almost equally distributed on  $\mathds{S}^{\N-1}$ having a grid length between $2^{-j/2-1}$ and $2^{-j/2}$. 

Given $\xi^\nu_j\in\mathds{S}^{\N-1}$, we consider
\bel{*R xi natural}
^*{\bf R}^\nu_j~=~\left\{x\in\R^\N~\colon \left|x-\left(\nabla_\xi\Phi\right)\left(0,\xi^\nu_j\right)\cdot \xi^\nu_j\right|\leq\c 2^{-j},~\left| x-\left(\nabla_\xi \Phi\right)\left(0,\xi^\nu_j\right)\right|\leq\c 2^{-j/2}\right\},
\eeq
where $\c>0$ is some large constant depending on $\Phi$. 
Define
\bel{Q* natural}
\Q_{r\t}^*~=~\bigcup_{j\colon2^{-j}\leq r} ~\bigcup_{\nu\colon\xi_j^\nu\in{{\mathds{S}^{\N-1}}\cap \rm V_\t}} {^*{\bf R}}^\nu_j.
\eeq
Each $^*{\bf R}^\nu_j$ has a volume bounded by $\C \c^\N2^{-j}2^{-j\left({\N-1\over 2}\right)}$.  There are at most a constant multiple of $2^{j\left({\N-1\over 2}\right)}\prod\limits_{i=2}^n2^{-t_i\N_i}$ many $\nu$'s in the collection $\left\{ \xi^\nu_j\right\}_\nu$. A direct computation shows 
\bel{Q* natural norm}
\begin{array}{lr}\ds
	\vol\{\Q_{r \t}^*\}~\leq~\C~\sum_{j\colon2^{-j}\leq r}~\sum_{\nu\colon\xi_j^\nu\in\mathds{S}^{\N-1}\cap \rm V_\t } 2^{-j}2^{-j\left({\N-1\over 2}\right)}
	~\leq~\C~ r \prod_{i=2}^n2^{-t_i\N_i}.
\end{array}
\eeq

For $0<r<1$, we find
$\Q^*_{r\t}\subset\mathfrak  Q$  if $y\in \B_r$.
Thus, we can write
\bel{Q*Q}
\begin{array}{lr}\ds
\int_{\mathfrak Q} \left|\left({^\natural}\F^\Delta\right)^* a(x)\right|dx
~\leq~\sum_{t_i \geq 0,~ i=2,\cdots,n}\int_{\mathfrak Q} \left|\left(\F^\Delta_\t\right)^* a(x)\right|dx
\\\\ \ds
~=~\sum_{t_i \geq 0,~ i=2,\cdots,n}\int_{\Q_{r\t}^*} \left|\left(\F^\Delta_\t\right)^* a(x)\right|dx~+\sum_{t_i \geq 0,~ i=2,\cdots,n}\int_{\mathfrak Q\setminus\Q_{r\t}^*} \left|\left(\F^\Delta_\t\right)^* a(x)\right|dx.
\end{array}
\eeq
\v
Let $\sigma(y,\xi)\in\S^{-\m}_\rho$, $0<\m\leq {\N-1\over 2}$ satisfying the differential inequality in (\ref{Class}). 
We claim
\bel{F* tri L^2-L^p}
\begin{array}{cc}\ds
	\left\|\left(\F^\Delta_\t\right)^*  f\right\|_{\L^2(\R^\N)}~\leq~\C~\prod_{i=2}^n2^{-\varepsilon_it_i}2^{ ({\N\over 2}-\m )\max\limits_i {t_i} }\left\| f\right\|_{\L^p\left(\R^{\N}\right)},\qquad
	{\m\over \N}~=~{1\over p}-{1\over 2}
\end{array}
\eeq
for some $\varepsilon_i =\varepsilon(\rho _i)>0, ~i=2,\cdots, n$.

Denote 
\bel{Delta_l}
\Delta_\t (\xi)~=~\delta_\t(\xi)\sum_{j>2t_i,~i=2,\cdots,n}\phi_j(\xi),\qquad t_i\geq 0. 
\eeq
Consider 
\bel{F*local}
\begin{array}{cc}\ds
	\left(\F^\Delta_{\t }\right)^*f(x)~=~\int_{\R^\N}e^{2\pi \i x\cdot\xi} \mathcal S_{\t }^*f(\xi)d\xi,
\\\\ \ds
\mathcal S_{\t }^*f(\xi)~=~\int_{\R^\N}e^{-2\pi \i \Phi(y,\xi)}\bar\Delta_\t(\xi)\bar\sigma(y,\xi)dy.
\end{array}
\eeq

Recall  the result in Section \ref{sec:L^2 of F }, we find each $\mathcal S_{\t }^*$ is bounded on $\L^2(\R^\N).$  Indeed,  $\sigma(y,\xi)$ satisfies (\ref{Class}). By applying Plancherel theorem, it is suffice  to show 
\bel{S*j norm}
\left\| \mathcal S^*_{\t } f\right\|_{\L^2(\R^\N)}~\leq~\C~\prod_{i=2}^n2^{-\varepsilon_it_i}2^{ ({\N\over 2}-\m )\max\limits_i {t_i} }  \left\| f\right\|_{\L^p\left(\R^{\N}\right)},\qquad
{\m\over \N}~=~{1\over p}-{1\over 2}
\eeq
for some $\varepsilon_i =\varepsilon(\rho _i)>0, ~i=2,\cdots, n$. 

H\"older inequality implies
\bel{SS*}
\left\|\mathcal S^*_{\t }f\right\|_{\L^2(\R^\N)}^2~\leq~\left\| \mathcal S_{\t }\mathcal S^*_{\t }f\right\|_{\L^{p\over{p-1}}(\R^\N)}  \left\|f\right\|_{\L^p(\R^\N)}.
\eeq

We prove (\ref{S*j norm}) by showing
\bel{SS*norm}
\left\| \mathcal S_{\t }\mathcal S^*_{\t }f\right\|_{\L^{p\over{p-1}}(\R^\N)}~\leq~
\C~\prod_{i=2}^n2^{-2\varepsilon_it_i}  2^{ (\N-2\m )\max\limits_i {t_i} }   \left\|f\right\|_{\L^p(\R^\N)}, 
\qquad {2\m\over \N}~=~{1\over p}-{{p-1}\over p}.
\eeq

From direct computation, we find that kernel of $\mathcal S_{\t }\mathcal S^*_{\t }$ 
is a distribution equal to
\bel{SS* kernel}
\begin{array}{cc}\ds
	\V_{\t}(x,y)~=~\int_{\R^\N}e^{2\pi \i\big[\Phi(x,\xi)-\Phi(y,\xi)\big]}\Delta_\t(\xi)\sigma(x,\xi)\bar\Delta_\t(\xi)\bar\sigma(y,\xi)d\xi
\end{array}
\eeq
whenever it is well defined at $(x,y)\in\R^\N\times\R^\N$.

Let $\phi_k, k\in\Z$ defined in (\ref{phi_j}). Recall that $\Phi$ is homogeneous of degree $1$ in $\xi$. Consider
\bel{V_lk}
\begin{array}{lr}\ds
	\V_{\t k}(x,y)~=~\int_{\R^\N} e^{2\pi\i\big[\Phi(x,\xi)-\Phi(y,\xi)\big]} \sigma(x,\xi)\Delta_\t(\xi)\bar{\sigma}(y,\xi)\bar{\Delta}_\t(\xi)\phi_k(\xi)d\xi
	\\\\ \ds~~~~~~~~~~~~~~
	~=~2^{k\N} \int_{\R^\N} e^{2\pi\i2^k\big[\Phi(x,\xi)-\Phi(y,\xi)\big]} \sigma\left(x,2^k\xi\right)\Delta_\t\left(2^k\xi\right)\bar{\sigma}\left(y,2^k\xi\right)\bar{\Delta}_\t\left(2^k\xi\right)\phi_o(\xi)d\xi
	\\ \ds~~~~~~~~~~~~~~~~~~~~~~~~~~~~~~~~~~~~~~~~~~~~~~~~~~~~~~~~~~~~~~~~~~~~~~~~~~~~~~~~~~~~~~~~~~~~~~~~~~~~~~
	\hbox{\small{$\xi\mt 2^k \xi$,~~~~~$k\in\Z$}}.
\end{array}
\eeq
Note that $\delta_\t(2^k\xi)=\delta_\t(\xi)$ as defined in (\ref{delta_t}).
From (\ref{Delta_l}), we find
\bel{Delta_l k-dila}
\begin{array}{lr}\ds
	\Delta_\t\left(2^k\xi\right)\bar{\Delta}_\t\left(2^k\xi\right)\phi_o(\xi)
	~=~\delta_\t(\xi) \bar{\delta}_\t(\xi)\phi_o(\xi)\left[\sum_{{j>2t_i}\colon j=k-1,k,k+1}\phi_j\left(2^k\xi\right)\right]
	\left[\sum_{j>2t_i\colon j=k-1,k,k+1}\bar{\phi}_j\left(2^k\xi\right)\right]
\end{array}
\eeq
for $t_i\geq0,~ i=2,\cdots,n$.

Write $\Phi_{x\xi}(x,\xi)$ for the $\N\times\N$-matrix $\left[\frac{\p^2\Phi}{\p x\p\xi}\right](x,\xi)$. We have 
\bel{nablaPhi}
\nabla_\xi\Big[\Phi(x,\xi)-\Phi(y,\xi)\Big]
~=~\Phi_{x\xi}(x-y)+\O(1)|x-y|^2.
\eeq
\begin{remark}\label{rmk:small x-support}
	Momentarily, we assume that $\sigma\in\S^{-\m}_\rho$  has a sufficiently small $x$-support.
\end{remark}

From (\ref{nablaPhi}), we have 
\bel{nablaPhi ineq}
\left|\nabla_\xi\Big[\Phi(x,\xi)-\Phi(y,\xi)\Big]\right|
~\geq~\C~|x-y|
\eeq
for $|x-y|$ sufficiently small as $\Phi(x,\xi)$ satisfying the non-degeneracy condition in (\ref{nondegeneracy}).

Suppose $\sigma(x,\xi),\bar\sigma(y,\xi)\in\S^{-\m}_\rho,\; 0\leq\m<(\N-1)/2$. Recall  (\ref{delta_l Diff Ineq}), We have $0<\rho_i<{{\N_i}\over 2}$ as an necessity. $\xi\in \supp \delta_\t(\xi)\bar\delta_\t(\xi)\phi_0(\xi)$, we find  $|\xi_1|\sim1,\; |\xi_i|\sim2^{-t_i}$,  $0\leq t_i<j/2, \; i=2,\cdots,n$ and
\bel{symbols size}
\begin{array}{lr}\ds
	\left| \sigma\left(x,2^k\xi\right)\bar{\sigma}\left(y,2^k\xi\right)\right|~\leq~\prod_{i=1}^n \left({1\over 1+|2^{k}\xi_i|}\right)^{2\rho_i} 
	~\leq~2^{-2\m k} \prod_{i=2}^n2^{\rho_i t_i}
~=~2^{-2\m k} \prod_{i=2}^n2^{t_i\N_i } 2^{-2\varepsilon_it_i},
\end{array}
\eeq
where $2\varepsilon_i=\N_i-2\rho_i>0$.  On the other hand, $\delta_\t$ satisfies the differential inequality in (\ref{delta_l Diff Ineq}). From  direct computation, we obtain
\bel{sigma delta diff}
\begin{array}{lr}\ds
	\left|\nabla_\xi^N \sigma(x,2^k\xi)\bar\sigma(y,2^k\xi)\Delta_\t(2^k\xi)\bar\Delta_\t(2^k\xi)\phi_0(\xi)\right|
	~\leq~\C_N~2^{-2\m k}2^{\max\limits_i {t_i}N} \prod_{i=2}^n2^{t_i\N_i} 2^{-2\varepsilon_it_i}
\end{array}
\eeq
for every $N\geq0$.

Let $\V_{\t k}(x,y)$ defined in (\ref{V_lk}). By using  an $N$-fold integration by parts {\it{w.r.t} } $\xi$ shows
\bel{Vtk}
\begin{array}{lr}\ds
	\left|\V_{\t k}(x,y)\right|~\leq~\C~\left[2^{-2\m k} \prod_{i=2}^n2^{t_i\N_i} 2^{-2\varepsilon_it_i} \right]
	\left[2^{k\N}\prod_{i=2}^n2^{-t_i\N_i}\right] \left[2^{k-\max\limits_i {t_i}} |x-y|\right]^{-N}
	\\\\ \ds
	~~~~~~~~~~~~~~~~~~=~\C~2^{ \max\limits_i {t_i} (\N-2\m )} 2^{ (k-\max\limits_i {t_i}) (\N-2\m )}\prod_{i=2}^n2^{-2\varepsilon_it_i} \left[2^{k-\max\limits_i {t_i}} |x-y|\right]^{-N}.
\end{array}
\eeq
Choose 
\bel{N,M lambda}
\begin{array}{cc}\ds
	N=0~~~\hbox{if}~~~ 2^{k-\max\limits_i {t_i}}\leq|x-y|^{-1}\qquad \hbox{or}\qquad N=\N~~~\hbox{if}~~~ 2^{k-\max\limits_i {t_i}}>|x-y|^{-1}.
\end{array}
\eeq

Recall $\V_\t$ defined in (\ref{SS* kernel}) which is the kernel of $\mathcal{S}_\t\mathcal{S}^*_\t$.  By using (\ref{Vtk})-(\ref{N,M lambda}), we find
\bel{K_l Size}
\begin{array}{lr}\ds
	\left|\V_\t(x,y)\right|
	~\leq~\C~2^{ \max\limits_i {t_i} (\N-2\m )}\prod_{i=2}^n2^{-2\varepsilon_it_i}\left({1\over |x-y|}\right)^{\N-2\m}.
\end{array}
\eeq

By applying Hardy-Littlewood-Sobolev inequality  \cite{Hardy-Littlewood}-\cite{Sobolev}, we obtain  (\ref{SS*norm}).

Observe that the extra assumpton on $\supp \sigma$ made in  {\bf Remark \ref{rmk:small x-support}} 
can be removed because $\sigma(x,\xi)$ has a compact support in $x$.

By using Schwartz inequality and (\ref{Q* natural norm}),  we find
\bel{Local est*}
\begin{array}{lr}\ds
	\int_{\Q_{r\t}^*} \left|\left(\F^\Delta_\t\right)^* a(x)\right|dx~\leq~\C~	\left\|\left(\F^\Delta_\t\right)^*  a\right\|_{\L^2(\R^\N)}~r^{1\over 2}\prod_{i=2}^n2^{-{{{t_i\N_i}}\over2}}.
\end{array}
\eeq

From (\ref{Local est*}), by using (\ref{F* tri L^2-L^p}) with $\m={{\N-1}\over 2}$ ,we have
\bel{Ft Q*rt}
\begin{array}{lr}\ds
\int_{\Q_{r\t}^*} \left|\left(\F^\Delta_\t\right)^* a(x)\right|dx
~\leq~\C~2^{\max\limits_i \left\{{t_i}\over2\right\} } \prod_{i=2}^n2^{-\varepsilon_it_i}  \left\| a\right\|_{\L^p\left(\R^{\N}\right)}~ r^{1\over 2}\prod_{i=2}^n2^{-{{{t_i\N_i}}\over2}}
\\\\ \ds
~~~~~~~~~~~~~~~~~~~~~~~~~~~~~~~~\leq~\C~ r^{-\N+{\N\over p}} ~r^{1\over 2}2^{\max\limits_i \left\{{t_i}\over2\right\} }   \prod_{i=2}^n2^{-{{{t_i\N_i}}\over2}}
2^{-\varepsilon_it_i}
\\\\ \ds
~~~~~~~~~~~~~~~~~~~~~~~~~~~~~~~~=~\C~  r^{-\N+{{\N-1}\over2}+{\N\over 2}}~r^{1\over 2} 2^{\max\limits_i \left\{{t_i}\over2\right\} }   \prod_{i=2}^n2^{-{{{t_i\N_i}}\over2}}2^{-\varepsilon_it_i}
\\\\ \ds
~~~~~~~~~~~~~~~~~~~~~~~~~~~~~~~~\leq~\C~ \prod_{i=2}^n 2^{-\varepsilon_it_i}.
\end{array}
\eeq

\begin{remark}\label{rmk:Lemma Two}
	$\Lambda^*_{\t j}$  satisfies  (\ref{Result Diff})-(\ref{Result Q}) with $\Q_{r}$ replaced by $\Q_{r\t}^*$.
\end{remark}
This can be verified by carrying out an analogue of Section \ref{sec:geometric} and Section \ref{sec:Lemma One}.

The same argument in (\ref{F_t cancella})-(\ref{Sum2}) shows that $\left(\F^\Delta_{\t j}\right)^*$ satisfies 
\bel{natural F*norm in Q_r}
\begin{array}{lr}\ds
	\sum_{j>0}~\sum_{0\leq t_i<j/2, ~i=2,\ldots,n}~\int_{\mathfrak Q\setminus\Q_{r\t}^*}\left|\F^\Delta_{\t j}  a(x)\right|dx
	~\leq~\C.
\end{array}
\eeq
 Combining (\ref{Q*Q}), (\ref{Ft Q*rt}) and (\ref{natural F*norm in Q_r}), we conclude that
\bel{natural F*}
\int_{\mathfrak Q} \left|\left({^\natural}\F^\Delta\right)^* a(x)\right|dx~\leq~\C
\eeq
for $0<r<1.$

\section{$\L^p$-estimate of $\F$}\label{sec:L^p of F}
\setcounter{equation}{0}

In this section, we prove (\ref{Result One}) by proceeding with a complex interpolation argument in analogue to 
{\bf 4.9}, chapter IX  of Stein \cite{Stein}.

Let $\sigma(x,\xi)\in\S^{-\m}_\rho$ for $0\leq\m\leq{\N-1\over 2}$. Recall $\rho_i=\m\theta_i\ge0$ for ${\N_i-1\over \N-1}<\theta_i<{\N_i\over \N-1}$, $i=1,2,\ldots,n$. 

We consider a family of analytic operators
\bel{T_zf}
\begin{array}{lr}\ds
	\T_z f(x)~=~e^{(z-\vartheta)^2}\int_{\R^\N} e^{2\pi\i \Phi(x,\xi)} \sigma(x,\xi)\prod_{i=1}^n \Big(1+|\xi_i|^2\Big)^{\gamma_i(z)/2} \Hat{f}(\xi)d\xi,
	~~~~~
	0\leq\Re z\leq1,
\end{array}
\eeq
where 
\bel{gamma*_i}
\vartheta~=~{2\m\over \N-1},\qquad \gamma_i(z)~=~\m \theta_i-z \left({\N-1\over 2}\right)\theta_i,\qquad i~=~1,2,\ldots,n.
\eeq
Observe that 
\[
e^{(z-\vartheta)^2}~=~\exp\Bigg\{ (\Re z-\vartheta)^2+2\i (\Re z-\vartheta)\Im z-(\Im z)^2\Bigg\}
\]
decays rapidly as $|\Im z|\mt\infty$. Consequently, we have
\bel{DIFF INEQ1}
\left|\partial_\xi^\alpha e^{(z-\vartheta)^2} \sigma(x,\xi) \prod_{i=1}^n \Big(1+|\xi_i|^2\Big)^{\gamma_i(z)/2}\right|~\leq~\C_\alpha\prod_{i=1}^n \left({1\over 1+|\xi_i|}\right)^{\Re z \left({\N-1\over 2}\right)\theta_i +|\alpha_i|}
\eeq
for every multi-index $\alpha$.

From (\ref{DIFF INEQ1}), $e^{(\i \Im z-\vartheta)^2} \sigma(x,\xi) \prod\limits_{i=1}^n \Big(1+|\xi_i|^2\Big)^{\gamma_i(\i\Im z)/2}\in \S^0_\rho$.
By applying (\ref{Result Three L2}), we find
\bel{EST T_0*}
\left\| \T_{0+\i\Im z} f\right\|_{\L^2(\R^\N)}~\leq~\C~\left\| f\right\|_{\L^2(\R^\N)}.
\eeq

On the other hand, for $\Re z=1,$    $e^{(1+\i \Im z-\vartheta)^2} \sigma(x,\xi) \prod\limits_{i=1}^n \Big(1+|\xi_i|^2\Big)^{\gamma_i(\i\Im z)/2}\in \S^{-{{\N-1}\over 2}}_\rho$.
(\ref{Result One H}) implies
\bel{EST T_18}
\left\| \T_{1+\i\Im z} f\right\|_{\L^1(\R^\N)}~\leq~\C_\rho~\left\| f\right\|_{\H^1(\R^\N)}.
\eeq

Note that $\langle \T_zf, g\rangle ~=~ \langle f, \T_z^*g\rangle $.  Recall  $(\ref{T_zf})$, we obtain 
\bel{T*zf}
\begin{array}{lr}\ds
	\T_z^* f(x)~=~e^{\bar{(z-\vartheta)^2}}
	\int_{\R^\N}\left\{\int_{\R^\N} e^{2\pi\i\left[x\cdot\xi-\Phi(y,\xi)\right]} \bar\sigma(y,\xi)\prod_{i=1}^n \Big(1+|\xi_i|^2\Big)^{\bar{\gamma_i(z)}/2} d\xi\right\}f(y)dy  
\end{array}
\eeq
for  $	0\leq\Re z\leq1.$

Similar to (\ref{DIFF INEQ1}),  we have 
\bel{DIFF INEQ1*}
\left|\partial_\xi^\alpha e^{\bar{(z-\vartheta)^2}}\bar\sigma(y,\xi) \prod_{i=1}^n \Big(1+|\xi_i|^2\Big)^{\bar{\gamma_i(z)}/2}\right|~\leq~\C_\alpha\prod_{i=1}^n \left({1\over 1+|\xi_i|}\right)^{\Re z \left({\N-1\over 2}\right)\theta_i +|\alpha_i|}
\eeq
for every multi-index $\alpha$.

From  (\ref{DIFF INEQ1*}), $e^{(1+\i \Im z-\vartheta)^2} \sigma(x,\xi) \prod\limits_{i=1}^n \Big(1+|\xi_i|^2\Big)^{\gamma_i(\i\Im z)/2}\in \S^{-{{\N-1}\over 2}}_\rho$. By using (\ref{F*Result}) , we have

\bel{EST T_1*H}
\left\| \T^*_{1+\i\Im z} f\right\|_{\L^1(\R^\N)}~\leq~\C_\rho~\left\| f\right\|_{\H^1(\R^\N)}.
\eeq
By duality between $\H^1$ and $\BMO$ spaces, we  also have
\bel{EST* T_1*}
\left\| \T_{1+\i\Im z} f\right\|_{\BMO(\R^\N)}~\leq~\C_\rho~\left\| f\right\|_{\L\infty(\R^\N)}.
\eeq
Note that 
\[
\T_\vartheta f(x)~=~ \F f,\qquad \vartheta~=~{2\m\over \N-1}.
\]
From (\ref{EST T_0*}) and (\ref{EST T_18})-(\ref{EST* T_1*}), 
by applying the complex interpolation theorem set out in {\bf 5.2}, chapter IV of Stein \cite{Stein}, we obtain 
\bel{Result A tri*}
\begin{array}{cc}\ds
	\left\| \F f\right\|_{\L^p(\R^\N)}~\leq~\C_{\rho~p}~\left\| f\right\|_{\L^p(\R^\N)},\qquad 
	\left|{1\over p}- {1\over 2}\right|~\leq~{\m\over \N-1}.
\end{array}
\eeq

\v

\noindent

{\small School of Science, Westlake University,
Hangzhou, 310030, China\\
email: wangzipeng@westlake.edu.cn}

{\small Department of Mathematics, University of British Columbia,
Vancouver, BC, V6T 1Z2, Canada\\
email: dou@math.ubc.ca}

{\small School of Mathematical Sciences, Fudan University,
Shanghai, 200433, China\\
email: zhangjiashu@fudan.edu.cn}

\end{document}